\documentclass[11pt]{article}
\usepackage[a4paper,textwidth=6.75in,textheight=9.95in,centering,headheight=14pt]{geometry}
\usepackage{amsmath,amssymb,amsthm,mathtools,xcolor}
\definecolor{link}{RGB}{18,68,100}
\usepackage[colorlinks=true,allcolors=link,bookmarksnumbered=true,
 pdftitle={Planar Kakeya averages and restricted Radon transforms with general direction measures}]{hyperref}
\allowdisplaybreaks[2]
\numberwithin{equation}{section}
\newtheorem{thm}{Theorem}[section]
\newtheorem{lem}[thm]{Lemma}
\newtheorem{prop}[thm]{Proposition}
\newtheorem{cor}[thm]{Corollary}
\theoremstyle{remark}
\newtheorem{rem}[thm]{Remark}
\newcommand{\R}{\mathbb R}
\newcommand{\E}{\mathbb E}
\newcommand{\Pp}{\mathbb P}
\newcommand{\D}{\mathcal D}
\newcommand{\K}{\mathcal K}
\newcommand{\A}{\mathcal A}
\newcommand{\X}{\mathcal X}
\newcommand{\TubeCap}{\operatorname{Cap}}
\newcommand{\ind}{\mathbf 1}
\newcommand{\cost}{\mathcal L}
\newcommand{\supp}{\operatorname{supp}}
\newcommand{\arxiv}[1]{\href{https://arxiv.org/abs/#1}{arXiv:#1}}
\newcommand{\doi}[1]{\href{https://doi.org/#1}{doi:#1}}
\title{Planar Kakeya averages and restricted Radon transforms with general direction measures}
\author{Hanlin Liu, Yilun Chen, and Aoqi Zhang}
\date{}
\hypersetup{pdfauthor={Hanlin Liu, Yilun Chen, Aoqi Zhang}}
\newcommand{\papertitle}{%
  \begin{center}
   {\LARGE\bfseries Planar Kakeya averages and restricted Radon\\[3pt]
transforms with general direction measures\par}
   \vspace{1em}
   {\small\MakeUppercase{Hanlin Liu, Yilun Chen, and Aoqi Zhang}\par}
  \end{center}%
}
\DeclareMathSizes{10}{10}{8}{6}
\begin{document}
\fontsize{10}{11.7}\selectfont
\setlength{\abovedisplayskip}{5.25pt plus 2pt minus 2pt}
\setlength{\belowdisplayskip}{5.25pt plus 2pt minus 2pt}
\pagestyle{myheadings}
\markright{\textcolor{link}{\small\sffamily Planar Kakeya averages and restricted Radon transforms}}
\thispagestyle{plain}
\papertitle

\begin{abstract}
We relate planar Kakeya averages to mixed norms of the Radon
transform for arbitrary finite measures on directions. For each
nonnegative $f\in L^1+L^2$ there is a positive linear contraction
$S_f$ on both spaces such that the centred tube averages of
$S_f f$ dominate all translated tube averages of $f$ up to a
factor $\sqrt3$. The same choice works for every direction and
width in a slope chart. We determine the sharp cost of centring
in Lorentz spaces and give a positive matrix criterion for
restricted Radon estimates on the scaling line.

For $\sigma$-regular directions, $0<\sigma<1$, we determine
which boundary estimates in Oberlin's planar range hold.
At $p=1+\sigma$ and $r=p/(1-\sigma)$ the line transform maps
$L^{p,1}$ to $L^p(\mu;L^{r,p})$, with both Lorentz indices sharp.
For regular probabilities with fixed growth constants the
$p$-th power of this norm has order $1/(1-\sigma)^2$.
We also identify the threshold for logarithmic refinements of
critical growth and determine when estimates at separate widths
control the maximal function.
\end{abstract}

\section{Introduction}
How much information about a Radon transform is contained in
maximal averages over tubes? A tube tests an interval of parallel
lines. A transverse Lorentz norm tests arbitrary sets of parallel
lines at all scales. We even allow the segment on each line to
slide independently. Theorem~\ref{thm:radon} recovers transverse
integrability from a weighted maximal estimate. On the scaling
line Theorem~\ref{thm:matrix} reduces the problem to tubes through
the origin and then to a matrix on angular intervals and widths.

The proofs separate two geometric questions. Given finitely many
tubes, how small can the input norm be if we prescribe a lower
bound for every average? The answer is a tree energy. Below
exponent two the costs of geometric widths add up to constants.
At and above two, the widths share a single tree. The second
question asks how efficiently we can place the tubes. For small
input exponents, centring follows from rearrangement. For large
ones we use random intercepts. The same construction gives one
compact set with optimal neighbourhood area at every scale for
any prescribed compact set of slopes.

Use one slope chart $s\in[0,1]$. Put
\[
 T_h(s;c,d)=\{(x,y)\mid |x-c|\le1,\ |y-sx-d|\le h\},\qquad
 \K_h f(s)=\sup_{c,d\in\R}\frac1{4h}\int_{T_h(s;c,d)}|f|.
\]
Here $0<h\le1$. Let $\mu$ be a nonzero finite positive Borel measure on
the chart, and write
\[
 B_{p,b}(h;\mu)=\|\K_h\|_{L^p(\R^2)\to L^b(\mu)},\qquad
 B_p(h)=B_{p,p}(h;\mu).
\]
We often suppress $\mu$. Bounded coverings give equivalent results
for unit rectangles, and finitely many rotated charts cover all lines.
Constants in $\lesssim$ and $\asymp$ may depend on exponents and assumed
growth constants unless otherwise specified, never on the number of scales.

\subsection{Single widths and a maximal inequality}
Let $\D_n$ be the four-adic intervals in $[0,1]$ of levels $0$ through $n$.
We use half-open cells, including $1$ in the rightmost cell.
For $h=4^{-n}$ and $q>1$ define
\[
 C_q(n,\mu)=\sup_{\substack{J\in\D_n\\\mu(J)>0}}
  \frac{1}{\mu(J)}\sum_{\substack{I\in\D_n\\ I\subseteq J}}
                       \frac{\mu(I)^q}{|I|}.
\]
A single grid suffices even for measures charging its boundaries.

\begin{thm}\label{thm:one}
For $1<p<\infty$ and $h=4^{-n}$,
\begin{equation}\label{eq:one}
 B_p(h)^{p'}\asymp h^{2-p'} C_{p'}(n,\mu)\quad(1<p\le2),\qquad
 B_p(h)^p\asymp C_2(n,\mu)\quad(2\le p<\infty).
\end{equation}
For $p<b<\infty$, put $a=\min(p,2)$. Then
\begin{equation}\label{eq:off}
 B_{p,b}(h)^p\asymp
 h^{a-2}\sup_{I\in\D_n}|I|^{1-a}\mu(I)^{p/b}.
\end{equation}
\end{thm}

The full result, including $0<b<p$ and joint measures on slopes and
widths, is Theorem~\ref{thm:trace}. Arbitrary widths can be rounded up
to the next four-adic width by inclusion and a covering by four translates.
A small disc gives $B_{1,b}(h)=\mu([0,1])^{1/b}/(4h)$ and a tube
at a support point gives $B_{p,\infty}(h)=(4h)^{-1/p}$ by continuity.

\begin{thm}\label{thm:maximum}
If $1<p\le b<\infty$ and $v:(0,1]\to[0,\infty)$ is any finite-valued
function, then
\begin{equation}\label{eq:maximum}
 \left\| f\mapsto\sup_{0<h\le1} v(h)\K_h f\right\|_{L^p\to L^b(\mu)}
 \asymp \sup_{0<h\le1} v(h)B_{p,b}(h).
\end{equation}
For each $1<p<\infty$ and $0<b<p$ the upper bound fails in general, even for an absolutely
continuous probability measure and weights supported on a sequence of
widths tending to zero.
\end{thm}

In particular, one may divide by the actual norm at each width and
maximise. At $p=b=2$ with Lebesgue directions this gives the weight
$(1+\log(1/h))^{-1/2}$. Summing the squares of the separate estimates
with this weight gives a divergent series.

\subsection{Restricted Radon transforms}
Write
\[
 \X f(s,t)=\sup_{a\in\R}\frac12\int_{a-1}^{a+1}|f(x,sx+t)|\,dx,\qquad
 \mathcal R f(s,t)=\int_\R |f(x,sx+t)|\,dx.
\]
We denote the version of $\X$ with $a=0$ by $\X_0$. Mixed norms take
the transverse $t$ norm first. We use the Lorentz convention
$\|g\|_{r,u}=\|v^{1/r}g^*(v)\|_{L^u(dv/v)}$, where $g^*$ is the
decreasing rearrangement of $|g|$. The results include estimates for
the linear transforms by positivity.

\begin{thm}[A converse for tube averages]\label{thm:radon}
Let $1<p<r<\infty$ and $0<b<\infty$. Then
\begin{equation}\label{eq:radon}
  \|\X\|_{L^p\to L^b(\mu;L^{r,p})}
  \asymp \|\X_0\|_{L^p\to L^b(\mu;L^{r,\infty})}
  \asymp \left\|\sup_{0<h\le1} h^{1/r}\K_h\right\|_{L^p\to L^b(\mu)} .
\end{equation}
For $b\ge p$ the last norm is comparable to
$\sup_{0<h\le1} h^{1/r} B_{p,b}(h)$.
On the scaling line $1/r=2/p-1$, this last comparison holds for
all $b>0$, and one may also replace $\X$ by $\mathcal R$.
All comparisons allow infinite values.
\end{thm}

Here and below an $s_0$-Frostman measure satisfies $\mu(B(s,u))\le C u^{s_0}$
for $0<u\le1$. It is $s_0$-regular if the reverse inequality also holds
with a positive constant for centres on the support. To state the
geometric consequences we use $\sigma$ for the dimension.

\begin{cor}\label{cor:oberlin}
Let $0<\sigma<1$ and let $\mu$ be $\sigma$-regular. For $1<p,r<\infty$ and $1\le b<\infty$, the estimate
$\X_0:L^p\to L^b(\mu;L^r([-1,1]))$ holds precisely when
\begin{equation}\label{eq:region}
 \frac2p\le 1+\frac1r,\qquad
 \frac1p\le\frac1r+\frac{\sigma}{b},\qquad
 \frac{1-\sigma}{p}\le\frac1r,
\end{equation}
except that it fails when $p=1+\sigma$, $r=p/(1-\sigma)$ and $b\le p$.
The same statement holds with $\X$ in place of $\X_0$. For the whole
transverse line one must in addition require $r\ge p$.
The sufficient estimates require only the Frostman upper bound.
\end{cor}

\begin{thm}\label{thm:corner}
Let $0<\sigma<1$, $p=1+\sigma$ and $r=p/(1-\sigma)$.
For every $\sigma$-Frostman measure,
\begin{equation}\label{eq:corner}
 \|\mathcal R f\|_{L^p(\mu;L^{r,p})}\lesssim\|f\|_{p,1}.
\end{equation}
For $\sigma$-regular directions the input index $1$ cannot be increased
even with target $L^1(\mu;L^{r,\infty})$, and the transverse index $p$
cannot be decreased even on characteristic functions. Both obstructions
already hold for $\X_0$. For $\sigma$-regular $\mu$, $1\le u\le\infty$ and $0<b\le p$,
\begin{equation}\label{eq:spectrum}
 \|\K_h\|_{L^{p,u}\to L^b(\mu)}
 \asymp h^{-1/r}\big(1+\log(1/h)\big)^{1-1/u}.
\end{equation}
\end{thm}

At $p=3/2$, $B_p(h)$ has order $h^{-1/3}(1+\log(1/h))^{1/3}$
for the uniform four-adic Cantor measure with digits $0,3$ and order
$h^{-1/3}$ for $d\mu=ds/(2\sqrt{s})$. Both have maximal ball mass
of order $\sqrt u$ at radius $u$. See also Proposition~\ref{prop:spectrum}.

The next result tracks the constants as the dimension varies.
For $\alpha>0$ and $0<b<\infty$ define, over all four-adic cells,
\[
 M_\alpha\mu(s)=\sup_{I\ni s}\frac{\mu(I)}{|I|^\alpha},\qquad
 D_{\alpha,b}(\mu)=
 \begin{cases}
 \displaystyle\sup_I |I|^{-\alpha}\mu(I)^{p/b},& b\ge p,\\[3pt]
 \displaystyle\|M_\alpha\mu\|_{L^{b/(p-b)}(\mu)},& b<p .
 \end{cases}
\]
The dependence on the input exponent $p$ is understood.
Write $L(h)=1+\log(1/h)$.
\begin{thm}\label{thm:uniform}
Let $0<\sigma<1$, $p=1+\sigma$, $r=p/(1-\sigma)$ and $p\le v\le\infty$.
For every finite direction measure and $0<b<\infty$,
\begin{equation}\label{eq:uniformR}
 \|\mathcal R\|_{L^{p,1}\to L^b(\mu;L^{r,v})}^p
 \asymp (1-\sigma)^{-1-p/v}D_{\sigma,b}(\mu).
\end{equation}
This holds also for $\X_0$, even with offsets in $[-1,1]$.
The constants are absolute for $b\ge1$ and may depend only on $b$
when $b<1$. Infinite values are allowed.

If $0<b\le p$ and $\mu$ is a probability measure with
$c t^\sigma\le\mu(B(s,t))\le C t^\sigma$ for $s\in\supp\mu$ and
$0<t\le1$, then
\begin{align}
 \|\K_h\|_{L^{p,1}\to L^b(\mu)}^p
 &\asymp h^{\sigma-1}\min\{L(h),(1-\sigma)^{-1}\},
 \label{eq:uniformK}\\
 \|\K_h\|_{L^{p,u}\to L^b(\mu)}
 &\asymp h^{-1/r}\big(p'+\log(1/h)\big)^{1/u'}
 \quad(p\le u\le\infty).\label{eq:uniformU}
\end{align}
The constants in these two comparisons depend only on $c,C$.
Among the growth assumptions, the upper estimates use only $C$
and the lower estimates only $c$.
\end{thm}
Thus a logarithm reappears in \eqref{eq:uniformK} when $(1-\sigma)L(h)\le1$.
For $1<u<p$ see \eqref{eq:interpolation}, sharp at fixed $\sigma$.
Theorem~\ref{thm:fine} treats $1\le v<p$ at fixed exponents.
Corollary~\ref{cor:match} identifies all matching indices $1\le u=v\le p$.

Uniform regularity is possible. Use all children with equal weights
when $\lfloor j\sigma\rfloor$ increases and just the left child otherwise.
Occupied cells have mass $4^{-\lfloor j\sigma\rfloor}$. A ball centred
on the support contains one such cell and meets boundedly many at a
comparable scale.

\subsection{Centred tubes and the full line transform}
There is a single change of input which brings every test tube
to the origin. Write $\K_h^0$ for the average of $|f|$ on $T_h(s;0,0)$
and set $\mathcal H=\{4^j:j\in\mathbb Z\}$. On pairs of
$h\in\mathcal H$ and four-adic cells $I\subset[0,1]$ put
\begin{equation}\label{eq:matrix}
 \omega\{(h,I)\}=\frac{h^2}{|I|},\qquad
 (\mathcal T a)_h(s)=h^{2/p}\sum_{I\ni s}\frac{a_{h,I}}{|I|}.
\end{equation}

\begin{thm}[Centred tests]\label{thm:matrix}
For each nonnegative $f\in L^1+L^2$ on the plane there is
a positive linear operator $S=S_f$, contractive on both $L^1$
and $L^2$, such that for every $s\in[0,1]$ and $0<h\le1$,
\begin{equation}\label{eq:centre}
 \K_h f(s)\le\frac1{2h}\int_0^{2h}(\X f(s,\cdot))^*(t)\,dt
                     \le\sqrt3\,\K_h^0(Sf)(s).
\end{equation}
Let $1<p<2$, $1/r=2/p-1$, $0<b<\infty$ and $1\le u,v\le\infty$.
Then
\begin{align*}
 \|\mathcal R\|_{L^{p,u}\to L^b(\mu;L^{r,v})}
 &\asymp_p \| f\mapsto (h^{1/r}\K_h^0 f)_{h\in\mathcal H,\,h\le1}
                         \|_{L^{p,u}\to L^b(\mu;\ell^v)}\\
 &\asymp_p \|\mathcal T\|_{L^{p,u}(\omega)\to L^b(\mu;\ell^v)}.
\end{align*}
The first norm can also use $\X_0$ restricted to offsets in $[-1,1]$.
Only finitely supported arrays are needed in the last norm.
\end{thm}

In \eqref{eq:centre} the operator $S$ can depend on $f$ but
is independent of the widths, directions and exponents.
Section~\ref{sec:bush} proves this by rearranging positive sums
of indicators. One cannot require $Sf=f$, as is seen by translating a
compactly supported input far from the origin.

How much must one pay in $L^{p,u}$ for a single nonnegative
$g$ with $\K_h f(s)\le\K_h^0 g(s)$ for all $s,h$?
Theorem~\ref{thm:centcost} gives the sharp cost
$(2-p)^{-(1/u-1/2)_+}$ up to absolute constants for $1<p<2$.
At $p=2$ it is finite exactly for $u\ge2$. In this question $g$
can be chosen separately for each $p,u$.

Section~\ref{sec:end} passes from centred averages to the matrix
by a stopping argument. There is one Lorentz norm on all pairs
$(h,I)$, coupling the costs at different widths.
For $u>p$, Theorem~\ref{thm:large} gives an explicit density test.

\begin{cor}[Regular directions on the scaling line]\label{cor:scalereg}
Under the exponent assumptions of Theorem~\ref{thm:matrix}, let
$\mu$ be $\beta$-regular, $0<\beta\le1$. The norms in that theorem
are finite precisely when one of the following holds.
\begin{align*}
 &\beta>p-1,\quad u\le v,\quad \max(b,u)\le\beta p',\\
 &\beta=p-1,\quad b\le p,\quad u=1,\quad v\ge p .
\end{align*}
\end{cor}

At dimension $p-1$, a logarithmic improvement in the ball
masses changes the answer. The next statement includes the
borderline logarithm.

\begin{thm}[Logarithmic growth]\label{thm:logmass}
Take the exponents of Theorem~\ref{thm:matrix}. Suppose $\mu$ is a
probability and, on its support,
\begin{equation}\label{eq:loggrowth}
 \mu(B(s,t))\asymp t^{p-1}(1+\log(1/t))^{-\lambda}
              \qquad (0<t\le1),\qquad \lambda\ge0 .
\end{equation}
Set $\bar v=\min(v,p)$. The norms of Theorem~\ref{thm:matrix}
are finite precisely when $b\le p$, $u\le\bar v$ and
\begin{equation}\label{eq:logthreshold}
     \lambda>p-1-p(1/u-1/\bar v)
\end{equation}
where equality is also allowed precisely for $1<u<v<p$ or for
$u=1$ and $v\ge p$. In the bounded range the upper ball estimate
alone suffices.
\end{thm}

For example, at $b=p=3/2$ the pairs $(u,v)=(1,6/5)$ and
$(12/11,4/3)$ have the same threshold $1/4$. At $\lambda=1/4$
only the second pair gives a bound. The distinction comes from
the endpoints of a discrete fractional integral. Theorem~\ref{thm:mass}
gives the underlying test for arbitrary direction measures.

\subsection{When do the individual widths suffice?}
For $1<p<2$ and $1/r=2/p-1$ put
\[
 S_{b,u}=\sup_{0<h\le1}h^{1/r}\|\K_h\|_{L^{p,u}\to L^b(\mu)},
 \qquad
 M_{b,u}=\left\|f\mapsto\sup_{0<h\le1}h^{1/r}\K_h f
                              \right\|_{L^{p,u}\to L^b(\mu)} .
\]
For $u=p$ Theorem~\ref{thm:radon} shows that $M_{b,u}\asymp S_{b,u}$,
even below the diagonal. There is a precise obstruction to
extending this statement to other Lorentz indices.

\begin{thm}[Individual widths]\label{thm:swap}
Let $q=p'$, $0<b<\infty$ and $1\le u\le\infty$. Then
\begin{equation}\label{eq:swap}
 S_{b,u}\le M_{b,u}\asymp
 \|\mathcal R\|_{L^{p,u}\to L^b(\mu;L^{r,v})}
                  \qquad(\max(p,u)\le v\le\infty).
\end{equation}
For $0<b<q$, the comparison $M_{b,u}\asymp S_{b,u}$ holds
uniformly over all direction measures if and only if
\[
                         u=p\quad\mathrm{or}\quad b\ge\max(p,u).
\]
In the other cases with $b<q$, some probability measure has
$S_{b,u}<\infty$ and $M_{b,u}=\infty$. At $b=q$ the comparison holds for $u\le q$.
For $b>q$, or $b=q$ and $u>q$, both norms are always infinite.
All assertions hold also with $\K_h^0$ in place of $\K_h$.
\end{thm}

For $u<p$ the counterexample below is absolutely continuous.
For $u>p$ it can be taken regular. The weight $h^{1/r}$ is fixed
throughout. Theorem~\ref{thm:maximum} allows arbitrary weights.
\subsection{Background and organisation}
C\'ordoba's planar rectangle maximal theorem \cite{Cordoba} concerns a
function on the plane. For the direction-valued operator the classical
$L^2$ estimate is Bourgain's \cite[(1.5)]{Bourgain}. See Keich
\cite[Section 1]{Keich} for the distinction, the range below two and
sharpness above two. Mitsis \cite[Theorem 3.1, Proposition 3.1]{Mitsis}
obtained growth estimates for $p\ge2$ and matching examples for regular
measures of dimension strictly between zero and one.
Zahl \cite[Theorem 1.2]{Zahl} gave a tube estimate with an arbitrarily
small power loss in a more general line-space setting.
Orponen and Roy \cite[Theorem 1.7, footnote 2 and Appendix A]{OR} proved
the planar Frostman bound for $p\le1+\sigma$ up to powers of the logarithm,
including an argument of Rogers. Their restricted Nikod\'ym theorem
concerns a different operator. The logarithm in \eqref{eq:spectrum}
and the local test \eqref{eq:one} distinguish the critical behaviour of
measures with the same upper growth.

Oberlin and Stein \cite[Theorem~1]{OS} obtained the mixed-norm estimates
for the full Radon transform with Lebesgue directions. In
Corollary~\ref{cor:scalereg}, the Lebesgue case $p=3/2$, $u=b=v=3$
includes Christ's classical Lorentz bound \cite{Christ}, see also
\cite[Theorem~1.1]{Sato}. For fractional
directions Oberlin \cite[(1.2)--(1.4), Theorem 1.1]{Ob} identified
\eqref{eq:region} and proved sufficiency with all inequalities strict.
Oberlin singled out the corner and used the two-offset intersection
bound \cite[(2.1)--(2.2)]{Ob}. Truncation by the smaller area already
gives a restricted estimate at one height and length. Section~\ref{sec:end}
sums over all heights and lengths with sharp dependence on $\sigma$.
In normal coordinates the offset is $t/\sqrt{1+s^2}$ and arclength
is $\sqrt{1+s^2}\,dx$. Thus our estimates for $\X$ apply to the
bounded segments and offsets of \cite{Ob}, as do the lower tests
in Corollary~\ref{cor:oberlin} after a fixed dilation.

H\"older gives tube bounds from X-ray estimates. Richard Oberlin
\cite[Section 1]{RO} discusses the difficulty of reversing this step.
Theorem~\ref{thm:radon} gives a quantitative planar converse. Li and Liu
\cite[Theorem 1.1]{LL} bound moments of projections using input energies
and potentials. D\k{a}browski, Orponen and Villa
\cite[Theorem 1.2 and Remarks 1.5--1.6]{DOV} and Yi
\cite[Theorem 1.2]{Yi} consider Frostman inputs and invariant directions.
Here the input is a function on the plane and the directions can be singular.

Sections~\ref{sec:model}--\ref{sec:upper} compare prescribed averages with
a tree problem. Section~\ref{sec:bush} also proves the centring
inequality \eqref{eq:centre}. Sections~\ref{sec:trace}--\ref{sec:end}
pass from the tree to direction measures and derive the matrix.
Section~\ref{sec:mass} tests the resulting line transform by
translating a sequence according to cell masses.
Section~\ref{sec:simultaneous} uses the random placement
to control all sections for prescribed slopes. We then identify
a tree minimising the model cost for given level counts
simultaneously for all input exponents $1<p<\infty$.
Appendix~\ref{sec:loss} treats the limiting centring problem at $p=2$.

The companion draft \emph{Planar Kakeya averages and the
distribution of midpoints} uses a Cauchy process for prescribed
angular intervals. The quadratic energies agree up to constants
on a slope chart. The two upper bounds are proved independently.

\paragraph{Methodology and use of AI.}
OpenAI Codex was used extensively in choosing the problems,
formulating results, developing and checking the proofs, searching
the literature and drafting the paper. In particular, Codex (GPT-6)
proposed the simultaneous centring theorem, its sharp Lorentz
cost, the matrix reduction, the large-index density
criterion, the mass-scale tests, the logarithmic threshold,
the criterion for individual widths and the extremal tree argument in this revision.
The accompanying Python scripts include finite linear programmes
with rational certificates, exact area computations and checks
of tree recursions. No proof depends on those tests.
\section{Prescribing many averages}\label{sec:model}
For $0<h\le1$ let
\[
 \A_h f(s)=\sup_{|B|=2h}\frac1{2h}\int_B\X f(s,t)\,dt.
\]
The supremum runs over measurable $B\subset\R$. By Fubini,
$\K_h f\le\A_h f$. We always take Borel representatives. On each
line the average is lower semicontinuous in the centre by Fatou's lemma
(endpoints have zero length), so rational centres suffice even
for an exceptional slice. Changing representatives affects only a null
set of offsets for each fixed slope. In fact, for any $1\le p<\infty$,
\begin{equation}\label{eq:slice}
 \|\X f(s,\cdot)\|_p\le 2^{-1/p}\|f\|_p.
\end{equation}
This follows by H\"older on each interval and integration over all $x$.
For $g=\X f(s,\cdot)$ the formula
\[
 2h\A_h f(s)=\int_0^{2h}g^*(u)\,du
 =\int_0^\infty\min(2h,|\{t\mid g(t)>z\}|)\,dz
\]
gives joint measurability by layer cake. In $\K_h$ each
fixed-translation average is continuous for $h>0$ by local dominated
convergence off the tube boundary. Rational translations therefore suffice.

A test for $\A_h$ is an average over a set
\begin{equation}\label{eq:ribbon}
 P=\{(x,sx+t)\mid t\in B,\ |x-a(t)|\le1\},\quad |B|=2h,
\end{equation}
where $a$ is measurable. These sets have area $4h$. They give the full
supremum by taking the first of countably many centres approximating
the slice supremum. For two such sets,
\begin{equation}\label{eq:pair}
 \frac{|P_i\cap P_j|}{|P_i||P_j|}\lesssim \frac{1}{d_{ij}},
 \qquad d_{ij}=\max(h_i,h_j,|s_i-s_j|).
\end{equation}
Indeed, the smaller area gives one bound and the change of variables
$(x,y)\mapsto(y-s_i x,y-s_j x)$ gives the other for distinct slopes.

Fix a finite list $(s_i,h_i)$, with repetitions allowed. Initially all
$h_i$ are four-adic. For nonnegative $u=(u_i)$ and $M=\K$ or $\A$ put
\[
 \cost_p(M,u)=\inf\{\|f\|_p^p\mid M_{h_i} f(s_i)\ge u_i\text{ for every }i\}.
\]
We use a standard weighted Hardy operator on a forest. Throughout, put
$a=\min(p,2)$ and $Q=a'$. A label has a path from a root down to its
assigned vertex, including both endpoints. Write $i\succ v$ when the
path of label $i$ visits vertex $v$. Use the following two choices.
\begin{itemize}
\item If $1<p<2$, take a separate tree for each distinct $h=4^{-n}$.
Use $\D_n$ in that tree and attach each label of width $h$ to the
level-$n$ interval containing its slope. At $v=I$ set
$\gamma_v=h^{2-Q}/|I|$.
\item If $2\le p<\infty$, take a single tree down to the finest width.
Attach label $i$ to the cell of length $h_i$ containing its slope.
Set $\gamma_v=1/|I|$ at $v=I$. Labels may occur at internal vertices.
\end{itemize}
Empty branches can be dropped. For a vector $z$ on the vertices put
\[
 Hz(i)=\sum_{v:\,i\succ v}\gamma_v^{1/Q}z_v,\qquad
 D_a(w)=\inf\left\{\sum_v z_v^a\ \middle|\ z\ge0,\ Hz\ge w\right\}.
\]

\begin{thm}\label{thm:model}
For $1<p<\infty$ and every finite list with four-adic widths,
\begin{equation}\label{eq:model}
 \cost_p(\A,u)\asymp_p \cost_p(\K,u)\asymp_p D_a(u^{p/a}).
\end{equation}
All powers of vectors are componentwise. In the upper bound for the
cost one may require $f$ to be supported in $[-1,1]\times[-24,24]$,
and require $c=0$, $|d|\le16$ in every test tube $T_{h_i}(s_i;c,d)$.
For $p\le2$ one can take every $d=0$ as well.
\end{thm}

\subsection{Positive separation}
For $1<a<\infty$ and $w\ge0$, let $L$ map $L^a$ to finitely many
coordinates by nonnegative $L^{a'}$ kernels. The least norm of
$f\ge0$ with $Lf\ge w$ equals
\begin{equation}\label{eq:sep}
 \sup_{\lambda\ge0,\ \lambda\ne0}
         \frac{\sum_i \lambda_i w_i}{\|L^*\lambda\|_Q}
\end{equation}
when the kernels are nonzero. Indeed the image of the positive unit
ball is compact by reflexivity. Subtracting the positive orthant gives
a closed convex downward-closed set. A separating functional must be
nonnegative and its support function is $\|L^*\lambda\|_Q$.
For $H$ the denominator to the power $Q$ is
\begin{equation}\label{eq:energy}
 \|H^*\lambda\|_Q^Q
    =\sum_v\gamma_v m_v(\lambda)^Q,\qquad
 m_v(\lambda)=\sum_{i\succ v}\lambda_i .
\end{equation}
Consequently, to prove \eqref{eq:model} for $p\le2$ it suffices to bound
the $Q$-norm of every positive sum of normalised indicators of
\eqref{eq:ribbon} by a constant times $\|H^*\lambda\|_Q$, and to obtain
the reverse bound for centred tubes. For the necessary inequality,
choose sets attaining half the required positive levels and use duality.
For the sufficient inequality apply \eqref{eq:sep} to the centred map
and restrict the input to its union of tubes.

\section{Rearrangement and separation of widths}\label{sec:bush}
Write $T_i^0=T_{h_i}(s_i;0,0)$. The first argument works for arbitrary
positive widths.
\begin{lem}\label{lem:bush}
For $2\le q<\infty$ and $c_i\ge0$,
\[
 \int_{\R^2}\Big(\sum_i c_i\ind_{P_i}\Big)^q
 \le 2\int_{\R^2}\Big(\sum_i c_i\ind_{T_i^0}\Big)^q .
\]
\end{lem}
\begin{proof}
Order the labels by nonincreasing width. On $P_i$ with normalised area,
the probability of $P_j$ for $j<i$ is at most
$\eta_{ij}=\min(1,h_j/|s_i-s_j|)$, taken to be one for equal slopes.
Indeed the two-offset map bounds the intersection area by
$4h_i h_j/|s_i-s_j|$. If $\Phi$ is increasing and convex on $[0,\infty)$,
\begin{equation}\label{eq:nested}
 \frac1{|P_i|}\int_{P_i}\Phi\Big(\sum_{j<i}c_j\ind_{P_j}\Big)
 \le \int_0^1\Phi\Big(\sum_{j<i}c_j\ind_{\{u\le\eta_{ij}\}}\Big)\,du .
\end{equation}
For $\Phi(z)=(z-b)_+$, integrate over the event that the sum exceeds
$b$. If this event has probability $v$, the result is at most
$\sum_{j<i}c_j\min(v,\eta_{ij})-bv$, bounded by the right side.
Piecewise linear interpolation on the finite set of possible sums proves
the claim, since the successive slopes are nonnegative and nondecreasing.

On $T_i^0$ write $t=y-s_ix$ and $u=|x|/(1-|t|/h_i)$, ignoring null
boundaries. Under normalised area, $\Pp(u\le z)=z/2$ for $0\le z\le1$,
by integrating over $t$. If $u\le\eta_{ij}$, then
\[
 |y-s_jx|\le |t|+h_j(1-|t|/h_i)\le h_j .
\]
Thus for $\Phi\ge0$ the right side of \eqref{eq:nested} is bounded by
twice the corresponding average on the centred tubes. Apply this with
$\Phi(z)=(z+c_i)^q-z^q$, which is increasing and convex for real
$q\ge2$. Multiplication by $|P_i|=|T_i^0|$ and summation telescope
exactly on both sides.
\end{proof}

The factor cannot be replaced by one for the tests \eqref{eq:ribbon}.
At slopes $0,h$ and common width $h$ both tests can equal
$\{|y|\le h,\ |y-hx|\le h\}$, of area $4h$. Each offset section has
horizontal length two. The centred tubes intersect in area $3h$.
For two unit coefficients the ratio of the integrals is therefore
$4\cdot 2^q/(3\cdot 2^q+2)>1$.

\begin{lem}\label{lem:band}
Given $h=4^{-n}$ and a finite positive slope measure $\nu$, put
\[
 F_h=\frac{1}{4h}\int\ind_{T_h(s;0,0)}\,d\nu(s).
\]
For $1<q<\infty$,
\[
 \|F_h\|_q^q\asymp_q h^{2-q}
              \sum_{I\in\D_n}\frac{\nu(I)^q}{|I|}.
\]
\end{lem}
\begin{proof}
For $r=4^{-j}$, $0\le j\le n$, take the band $h/(4r)<|x|\le h/r$
and add $|x|\le h/4$ to the $r=1$ band. These bands partition $|x|\le1$.
For slopes in a cell of length $r$ the intervals $sx+[-h,h]$ have a
common part of length at least $h$ and union of length at most $3h$.
The unions have bounded overlap since $|x|r>h/4$ except in the one-cell
case. At this $x$ the integral in $y$ before normalisation is comparable
to $h\sum_{|I|=r}\nu(I)^q$ by positivity and bounded overlap. Multiply
by the band length, comparable to $h/r$, and sum.
\end{proof}

\begin{lem}\label{lem:separate}
For a finite collection of four-adic widths let $F_h$ be as in
Lemma~\ref{lem:band}, with independently specified positive measures.
If $2<q<\infty$, then
\begin{equation}\label{eq:separate}
 \Big\|\sum_h F_h\Big\|_q^q\asymp_q\sum_h\|F_h\|_q^q .
\end{equation}
For $2\le q\le3$ the best upper constant for at most $N$ widths is
comparable, with absolute constants, to
$\min(N,(q-2)^{-1})^{q-1}$, using $+\infty$ when $q=2$.
\end{lem}
\begin{proof}
Write $F_h^+$ for the function with transverse half-width $2h$ and
unchanged denominator $4h$. Two translates in $y$ show
$\|F_h^+\|_q\le2\|F_h\|_q$. If $k\le h$ and $\tau=k/h$, then
\begin{equation}\label{eq:cross}
 \int F_k F_h^{q-1}\lesssim_q
 \tau^{1-2/q}\|F_k\|_q\|F_h\|_q^{q-1}.
\end{equation}
Indeed fix $|x|\le1$ and partition the $y$-axis into intervals $J$ of
length $h$. On each, $\sup_J F_h(x,\cdot)\le F_h^+(x,y)$ for $y\in J$.
Also
\[
 \frac1h\int_J F_k(x,z)\,dz\le 2\tau F_k^+(\tau x,\tau y)
 \qquad (y\in J).
\]
A $k$-interval meeting $J$ contributes length at most $2k$, and
$|\tau y-s\tau x|\le\tau(h+k)\le2k$. Multiply the two bounds, integrate
and use H\"older. Dilation in both coordinates costs $\tau^{-2/q}$.

Now add terms from wide to narrow. With $A_h=\|F_h\|_q$, telescoping
and Minkowski in $L^{q-1}(F_k\,dx\,dy)$ give
\begin{align*}
 \Big\|\sum_h F_h\Big\|_q^q
 &\le q\sum_k\left(\sum_{h\ge k}
           \left(\int F_kF_h^{q-1}\right)^{1/(q-1)}\right)^{q-1}\\
 &\lesssim_q \sum_k A_k\left(\sum_{h\ge k}
           (k/h)^{(q-2)/(q(q-1))}A_h\right)^{q-1}.
\end{align*}
H\"older and the $\ell^1$ convolution bound on the depth variable prove
the upper estimate. Positivity gives the lower one. For $2<q\le3$ the
kernel has sum $O((q-2)^{-1})$ and all preceding constants are bounded.
The elementary $N^{q-1}$ bound also applies at $q=2$.

For sharpness take $m=\min(N,\lfloor(q-2)^{-1}\rfloor)$, with $m=N$
at two. Use Lebesgue measure for each width $4^{-j}$, $m\le j<2m$.
Lemma~\ref{lem:band} gives $\|F_h\|_q^q\lesssim m$, since
$h^{2-q}\le4^2$. For $4^{1-m}\le x\le1$ and $x/4\le y\le3x/4$ each
$F_h=1/(2x)$. If $m\ge2$ the summed $q$-th power integrates to at least
a constant times $m^q\int_{4^{1-m}}^1x^{1-q}dx\gtrsim m^{q+1}$.
Divide by $O(m^2)$. For $m=1$ a single term suffices.
\end{proof}

Taking $q=p'$ in the three lemmas proves \eqref{eq:model} for $1<p<2$
by \eqref{eq:sep}--\eqref{eq:energy}. The loss as $p$ tends to two has
a geometric cause. With uniformly distributed slopes many widths have
the same density on a substantial part of the same cone.

\subsection{One centred input for all the tests}

\begin{proof}[Proof of the centring assertion in Theorem~\ref{thm:matrix}]
We use quadratic submajorisation, as in the interpolation theory
of Lorentz and Shimogaki, see \cite{CSZ}. We give the finite argument
to keep track of positivity and the constant.

Take any finite list of tests \eqref{eq:ribbon}, and put
\[
             F=\sum_i c_i\ind_{P_i},\qquad
             G=\sum_i c_i\ind_{T_i^0},\qquad c_i\ge0.
\]
For every $a\ge0$ we have
\[
          \int(F-a)_+^2\le 2\int(G-a)_+^2 .
\]
Indeed the proof of Lemma~\ref{lem:bush} applies verbatim since
$(z+c_i-a)_+^2-(z-a)_+^2$ is nonnegative, increasing and convex.
For $t>0$ set $a=G^*(t)$. By the triangle inequality,
\begin{align*}
 \left(\int_0^t (F^*)^2\right)^{1/2}
 &\le a\sqrt t+\sqrt2\left(\int_0^t(G^*-a)^2\right)^{1/2}
 \le\sqrt3\left(\int_0^t(G^*)^2\right)^{1/2}.
\end{align*}
The last inequality uses Cauchy--Schwarz in two dimensions and
$G^*\ge a$ on $(0,t)$. Thus the square of $F/\sqrt3$ is
submajorised by the square of $G$.

We claim that $UG=F/\sqrt3$ for some positive linear contraction
on both $L^2$ and $L^\infty$. Write $F/\sqrt3$ and $G$ as positive
constants $a_j,b_k$ on their disjoint level sets $E_j,D_k$,
respectively, omitting zeros. There is a matrix $w_{jk}\ge0$ with
\[
 \sum_k w_{jk}\le |E_j|,\qquad \sum_j w_{jk}\le |D_k|,\qquad
                 \sum_k w_{jk} b_k^2=|E_j|a_j^2 .
\]
Indeed the vectors on the left of the last equality, under the
first two constraints, form a compact convex set closed under
coordinatewise decrease in the positive orthant. To test membership
it suffices to use nonnegative linear functionals $(d_j)$. With
$d=\sum_j d_j\ind_{E_j}$, the required pairing is at most
$\int_0^\infty d^*(G^*)^2$, by rearrangement and the preceding
bound on initial intervals. This value is attainable by taking
$w_{jk}$ to be the lengths of intersections of the rank intervals
for $d_j$ and $b_k$, ordered separately by decreasing value.

For $x\in E_j$ define
\[
 Uv(x)=\frac{1}{|E_j|a_j}\sum_k w_{jk} b_k
                   \frac{1}{|D_k|}\int_{D_k} v ,
\]
and put $Uv=0$ elsewhere. Then $UG=F/\sqrt3$.
For $x\in E_j$, Cauchy--Schwarz gives
\[
 |Uv(x)|^2\le\frac1{|E_j|}\sum_k
                 \frac{w_{jk}}{|D_k|}\int_{D_k}|v|^2 .
\]
The row bounds give the $L^\infty$ contraction, the column bounds
the $L^2$ contraction. Thus the transpose is a positive contraction
on $L^1$ and $L^2$.

Fix $f\ge0$ in $L^1+L^2$. The class of all positive contractions
$S$ on both spaces is compact in the weak operator topology on
$L^2$. Indeed it is closed in the operator unit ball, which is compact for
that topology. The $L^1$ bound on $L^1\cap L^2$ is closed by
testing against bounded functions of finite support, and extends
by density. For each $G\in L^2\cap L^\infty$ the map
$S\mapsto\int G\,Sf$ is continuous, by approximating the $L^1$
part of $f$ in $L^1$ by $L^1\cap L^2$ functions.

For the given list the vectors $(\int_{T_i^0}Sf)_i$ therefore
form a compact convex set. Each nonnegative linear functional
with coefficients $c_i$ attains at least $\int Ff/\sqrt3$, by
taking $S$ to be the transpose just constructed. Separation as
in \eqref{eq:sep} gives a single $S$ with
$\int_{P_i}f\le\sqrt3\int_{T_i^0} Sf$ for all $i$.
These are closed conditions. Compactness gives one $S$ for
\emph{all} tests, proving the assertion by \eqref{eq:ribbon}.
\end{proof}

In particular for $1<p<2$ and $1\le u\le\infty$ the same $S$ satisfies
\begin{equation}\label{eq:lorcent}
                 \|Sf\|_{p,u}\lesssim_p\|f\|_{p,u}.
\end{equation}
Indeed split at rank $t$ and use the two contractions to obtain
\[
 (Sf)^*(t)\le t^{-1}\int_0^t f^*+
                   t^{-1/2}\left(\int_t^\infty(f^*)^2\right)^{1/2}.
\]
Multiply by $t^{1/p}$ and split both integrals into intervals
$[2^jt,2^{j+1}t]$. For $j<0$ the weights are $2^{j(1-1/p)}$,
for $j\ge0$ they are $2^{j(1/2-1/p)}$. Summing the $L^u(dt/t)$
norms gives \eqref{eq:lorcent}.
\section{Quadratic energy and random placement}\label{sec:upper}
For finite nonempty data $S$ put
\[
 \mathcal E(\lambda)=\sum_{i,j}\frac{\lambda_i\lambda_j}{d_{ij}},
 \qquad
 \TubeCap(S)=\left(\min_{\lambda\in\mathcal P(S)}\mathcal E(\lambda)\right)^{-1},
\]
where $\mathcal P(S)$ is the probability simplex. Include the diagonal,
and put $\TubeCap(\varnothing)=0$. For arbitrary widths attach label $i$
to the cell $I_i$ of length $h_i\le |I_i|<4h_i$ containing $s_i$.
Let $r(i,j)$ be the length of the smallest cell containing both
$I_i$ and $I_j$, and let $c(S)$ be the capacity for the tree kernel
$1/r(i,j)$ in place of $1/d_{ij}$.

\begin{lem}\label{lem:energy}
For nonnegative $\lambda$ on a finite list,
\begin{equation}\label{eq:tree}
 \mathcal E(\lambda)\asymp
 \sum_I\frac{m_I(\lambda)^2}{|I|}
 \asymp\mathcal E_*(\lambda):=\sum_{i,j}\frac{\lambda_i\lambda_j}{r(i,j)} .
\end{equation}
In particular $c(S)\asymp\TubeCap(S)$.
\end{lem}
\begin{proof}
The reciprocal lengths of common ancestors sum to between $1/r(i,j)$
and $4/(3r(i,j))$, and $d_{ij}\le r(i,j)$. Conversely,
$1/d_{ij}\le 4\sum_{r\ge d_{ij}}1/r$ over four-adic lengths at most one.
At each such length both labels are at or below this level and their
slopes belong to the same or adjacent cells. Bound adjacent products by
half the sum of the squares. The argument compares energies. There is
no corresponding reverse inequality for individual pairs across a grid
boundary.
\end{proof}

For centred tubes the left side of \eqref{eq:pair} is also bounded below
by a constant times $1/d_{ij}$. For $h_i\le h_j$ take
$|x|\le h_j/(2d_{ij})$ and $|y-s_ix|\le h_i/2$. Hence
\eqref{eq:pair} and Lemma~\ref{lem:energy} give both estimates needed
in \eqref{eq:sep} for $p=2$. This proves the quadratic case of
Theorem~\ref{thm:model}. For $p>2$ Jensen gives
$\A_h f(s)^{p/2}\le\A_h(|f|^{p/2})(s)$, so
$D_2(u^{p/2})\lesssim\cost_p(\A,u)$. To go in the other direction
we must realise prescribed values on small unions.

\subsection{A placement independent of the widths}
The lower bound
\begin{equation}\label{eq:union}
 \left|\bigcup_{i\in S}P_i\right|\gtrsim\TubeCap(S)
\end{equation}
follows by applying Cauchy--Schwarz to
$\sum_{i\in S}\lambda_i\ind_{P_i}/|P_i|$ with a minimising probability
in \eqref{eq:pair}. The following construction gives the matching
upper estimate for tubes. Its independence properties will matter in
Section~\ref{sec:simultaneous}.

\begin{lem}\label{lem:placement}
On every edge from a cell of length $r$ to a child put an independent
uniform variable on $[-12r,12r]$. Let $b(s)$ be the sum along the infinite
path of $s$, so $|b(s)|\le16$. At every fixed $|x|\le2$,
\begin{equation}\label{eq:placement}
 \E\left|\bigcup_{i\in S}
   \big(s_i x+b(s_i)+[-3h_i,3h_i]\big)\right|\lesssim c(S).
\end{equation}
The estimate holds within every subtree for labels attached at or below
its root. All labels of the same slope use the same intercept.
\end{lem}
\begin{proof}
At a cell $I$ of length $r$ denote by $S_I$ its labels and all labels
below it. Let $U_I$ be their union of intervals after subtracting the
common shift down to $I$, and write $\ell_I=\E|U_I|$. We prove
$\ell_I\le M c(S_I)$ by induction up the finite tree of attachment
cells. If some label is attached at $I$, a point mass there gives
$c(S_I)=r$, since the kernel is at least $1/r$ throughout this subtree.
The remaining shifts are at most $16r$, the slope variation contributes
at most $2r$ and the expanded radii are at most $3r$. Thus $|U_I|\le40r$.

Otherwise consider the nonempty children $J$. The sets $U_J$ are
independent and independent of the incoming shifts $X_J$. Points in
two of these untranslated sets are at distance at most
$2r+2(4r+3r/4)<12r$. The density of $X_J-X_{J'}$ is
$(24r-|z|)_+/(24r)^2$, hence at least a constant times $1/r$ on this
range. Integrating over the child sets and using independence gives
\[
 \E|(U_J+X_J)\cap(U_{J'}+X_{J'})|
       \gtrsim \ell_J\ell_{J'}/r.
\]
At multiplicity $1\le l\le4$, $l-1\ge\binom l2/2$. Put
$L=\sum_J\ell_J$ and $P=\sum_{J<J'}\ell_J\ell_{J'}$, in spatial order.
It follows that
\[
 \ell_I\le L-c_0P/r
\]
for an absolute $c_0>0$. Give mass $\ell_J/L$ to the minimiser on each
child. By induction its combined tree energy is at most
\[
 \frac M L+\frac{2P}{rL^2}
 \le\frac M{L-c_0P/r}\le\frac M{\ell_I}
\]
for $M\ge40$, $Mc_0\ge2$. Indeed the child energies cost at most
$\sum_J(\ell_J/L)^2 M/\ell_J=M/L$. The middle inequality uses
$(1-t)^{-1}\ge1+t$ with $t=c_0P/(rL)<1$. This includes the one-child case and proves the
induction.
\end{proof}

\begin{rem}\label{rem:cauchy}
At common width $h$ the area bound also follows from the Cauchy
construction of Babichenko et al.\ \cite[Theorem 1.6]{BP} and the
image estimate of Khoshnevisan, Schilling and Xiao
\cite[(3.8)--(3.9)]{KSX}. For standard Cauchy $X$ and $|x|\le1$,
$\Pp(|X(t)+xt|\le h)\asymp h/\max(t,h)$, so their bound on expected
neighbourhood length uses precisely our capacity up to constants.
\end{rem}

\subsection{The cost of levels}
For a set of labels $S$ let $\kappa_a(S)=D_a(\ind_S)$, with the forest
specified in Section~\ref{sec:model}. Formula \eqref{eq:sep} gives
\[
 \kappa_a(S)=
 \left(\min_{\lambda\in\mathcal P(S)}
     \sum_v\gamma_v m_v(\lambda)^Q\right)^{1-a}
 \quad(S\ne\varnothing).
\]
In particular $\kappa_2(S)\asymp\TubeCap(S)$. We recall the tree
strong capacitary inequality, cf.\ \cite[Theorem 5]{ACLM}. In the
finite setting the following direct proof suffices.
\begin{lem}\label{lem:layers}
For any nonnegative $w$,
\[
 D_a(w)\asymp_a \int_0^\infty
       \kappa_a(\{i\mid w_i>t\})\,a t^{a-1}\,dt .
\]
\end{lem}
\begin{proof}
The integral is comparable to $\sum_k2^{ka}\kappa_a(S_k)$,
$S_k=\{i\mid w_i>2^k\}$. For $Hz\ge w$, split the increment
$\gamma_v^{1/Q}z_v$ at each vertex according to the portions of its
path-height interval lying in $(2^k,2^{k+1}]$. The height before the
increment is the sum along the strict ancestors. For a path ending
above $2^{k+1}$ the pieces of index $k$ sum to $2^k$. Dividing these
pieces by $\gamma_v^{1/Q}$ gives $z_v^{(k)}$, so
$2^{ka}\kappa_a(S_{k+1})\le\sum_v(z_v^{(k)})^a$. Sum in $k$, using
$\sum_k(z_v^{(k)})^a\le z_v^a$. Conversely take the coordinatewise
supremum of the capacitary minimisers for $S_k$ multiplied by $2^{k+1}$.
It is admissible and its cost is bounded by the sum of their costs.
\end{proof}

\begin{proof}[Completion of Theorem~\ref{thm:model}]
For $p>2$ use the random function
$f=\max_i u_i\ind_{T_{h_i}(s_i;0,b(s_i))}$. Every required tube average
is at least its prescribed value. By layer cake and
Lemma~\ref{lem:placement},
\begin{equation}\label{eq:levelcost}
 \E\|f\|_p^p\lesssim
 \int_0^\infty\TubeCap(\{i\mid u_i>t\})\,p t^{p-1}\,dt
 \asymp D_2(u^{p/2}),
\end{equation}
using the substitution $v=t^{p/2}$ in Lemma~\ref{lem:layers}. Some
realisation has the required cost. Together with the necessary
inequality this proves the theorem.
\end{proof}

In particular the integral in \eqref{eq:levelcost} computes the cost
up to constants for every $p\ge2$, also at arbitrary widths. Indeed
rounding the widths changes the kernel by at most a factor four and
changes either maximal average by at most a constant. For $1<p<2$ the
same level formula holds with $\kappa_p$ of the rounded forest in place
of $\TubeCap$, by Lemma~\ref{lem:layers}. For instance, for all $h^{-1}$ terminal
cell midpoints at width $h$, $\TubeCap$ is comparable to $1/L(h)$ by
\eqref{eq:tree}. Every level costs at least one by Cauchy--Schwarz,
and equal masses attain this bound. A disc of radius $h/4$ with height
a sufficiently large multiple of $1/h$ attains
all levels one at cost $O(h^{2-p})$. Thus quadratic capacity alone
cannot give this cost below two.

Conversely, for $p\ge2$ the costs at separate widths need not add.
For each $m\le j<2m$ ask for level one at all level-$j$ midpoints
with width $4^{-j}$. The sum of the separate costs is comparable
to $\sum_{m\le j<2m}(1+j)^{-1}\asymp1$. On the shared tree the
capacity of the whole list equals that at depth $m$ for the kernel
$1/r(i,j)$. Indeed each finer label can be moved to its depth-$m$
ancestor, already in the list, without increasing energy. Hence the
joint cost is comparable to $1/m$.

\begin{cor}\label{cor:settest}
For finite data with four-adic widths, $\alpha_i\ge0$ and
$1<p\le b<\infty$,
\[
 \big\|f\mapsto(\K_{h_i}f(s_i))_i\big\|_{L^p\to\ell^b(\alpha)}
 \asymp_p
 \sup_{S\ne\varnothing}
   \frac{(\sum_{i\in S}\alpha_i)^{1/b}}{\kappa_a(S)^{1/p}}.
\]
For $p\ge2$ one may use $\TubeCap$ and arbitrary widths.
\end{cor}
\begin{proof}
Test on levels $\ind_S$ for necessity. For sufficiency let $u$ be the
output vector. If $M$ denotes the displayed supremum, Minkowski in
$\ell^{b/p}(\alpha)$ gives
\[
 \|u\|_{\ell^b(\alpha)}^p
 \le M^p\int_0^\infty\kappa_a(\{i\mid u_i>t\})\,p t^{p-1}\,dt.
\]
By Lemma~\ref{lem:layers} and Theorem~\ref{thm:model} the integral is
$O_p(\|f\|_p^p)$. The last assertion follows by rounding.
\end{proof}

\section{Trace norms for general measures}\label{sec:trace}
Let $\eta$ be a nonzero finite positive Borel measure on $[0,1]\times(0,1]$.
Push it onto labels by rounding each width up to $h=4^{-n}$ and keeping
the level-$n$ cell of its slope. Denote the resulting mass of each label
$i$ by $\alpha_i$. Use the forest of Section~\ref{sec:model}, now possibly
countable, and write
\[
 m_v=\sum_{i\succ v}\alpha_i,\qquad
 W(i)=\sum_{v:\,i\succ v}\gamma_v m_v^{Q-1}.
\]
In sums over $v$ zero-mass vertices are omitted. We write $u\ge v$ when
$u$ is a descendant of $v$, including equality. For $0<b<\infty$ put
$d=ab/p$ and let $\mathcal B$ be the norm of
$f\mapsto\K_h f(s)$ from $L^p(\R^2)$ to $L^b(d\eta(s,h))$, using the
usual quasi-norm if $b<1$.

\begin{thm}\label{thm:trace}
For $1<p<\infty$ and $0<b<\infty$ one has
\begin{equation}\label{eq:fulltrace}
 \mathcal B^{p/(a-1)}\asymp_{p,b}
 \|H\|_{\ell^a\to\ell^d(\alpha)}^Q\asymp_{p,b}
 \begin{cases}
 \displaystyle\sup_v\gamma_v m_v^{Q/d},&b>p,\\[4pt]
 \displaystyle\sup_v\frac1{m_v}\sum_{u\ge v}\gamma_u m_u^Q,&b=p,\\[6pt]
 \displaystyle\|W\|_{\ell^{d(a-1)/(a-d)}(\alpha)},&b<p .
 \end{cases}
\end{equation}
Replacing $\K$ by $\A$ changes the norm by at most a factor depending
on $p$. All comparisons are uniform under truncation.
\end{thm}

For restricted input below two the diagonal test simplifies to a
single cell even for joint measures, with an explicit sharp loss in
the constant as $p$ approaches either endpoint. See
Theorem~\ref{thm:restrictedjoint}.

\begin{proof}[Reduction to the tree]
For finitely many labels, \eqref{eq:model} gives
$\mathcal B^{p/a}\asymp\|H\|_{\ell^a\to\ell^d(\alpha)}$. Indeed the
necessary direction bounds $(M_{h_i} f(s_i))^{p/a}$ by $Hz$ with
$\sum z_v^a\lesssim\|f\|_p^p$, and the other direction realises levels
$(Hz)^{a/p}$ with cost $\lesssim\sum z_v^a$. Take the power $Q$.

For general measures first truncate to finitely many width classes.
If $h/4<t\le h$, then $\A_h\le\A_t\le4\A_h$ by rearrangement
and $\K_h\asymp\K_t$ by a tube covering.
In each occupied cell choose a slope
giving at least half the supremum of $\A_h f$ there. This proves the
upper estimate with these labels, since the paths do not depend on the
representative. For the reverse estimate choose one slope per cell and
use the tube realisation with common horizontal interval $[-1,1]$.
For any slope in the cell the original tube lies inside a tube of
half-width $2h$ with that slope, covered by two translates of width $h$.
Thus every slope in the cell attains at least half the level for $\K_h$.
Finally use monotone convergence over truncations, on both sides of
the norm comparison. For the middle test of \eqref{eq:fulltrace}
we work directly on the countable forest below, avoiding an
interchange of a supremum with a limit of ratios.
\end{proof}

\subsection{The tree inequalities}
We include the details to identify exactly which tests are used.
These estimates belong to the theory of weighted Hardy inequalities. See Arcozzi, Rochberg and Sawyer \cite[Theorem 3]{ARS},
Arcozzi et al.\ \cite[Theorem 2]{ACLM}, Arcozzi \cite[Theorem 1.4]{Arc} for $1<d<a$, and, for the full range
$0<d<a$ with sharp comparison constants, Kanjilal
\cite[Theorem 1.1]{Kan}. The simplification to a single cell for
$d>a$ uses our geometric weights.

\begin{proof}[Proof of the tree estimates in Theorem~\ref{thm:trace}]
Suppose $d\ge a$ and set $\theta=Q/d'\ge1$. By duality and
\eqref{eq:energy} the $Q$-th power of the norm is comparable to
\begin{equation}\label{eq:generaltest}
 T=\sup_v m_v^{-\theta}\sum_{u\ge v}\gamma_u m_u^Q .
\end{equation}
Testing the adjoint on the indicator of the labels below $v$ gives
necessity. For sufficiency let $g\ge0$ on the labels and let $Mg$ be
the supremum of its $\alpha$-averages along each path. The first vertices on paths where the average exceeds $t$, namely those
with average above $t$ and no such strict ancestor, have disjoint sets of labels.
The sum of $\gamma_v m_v^Q$ over vertices with such averages is
therefore at most $T\alpha(Mg>t)^\theta$. Layer cake gives the bound
\[
 TQ\int_0^\infty t^{Q-1}\alpha(Mg>t)^\theta\,dt
 \lesssim T\|Mg\|_{d'}^Q\lesssim T\|g\|_{d'}^Q .
\]
For the first inequality bound $\theta-1$ powers of
$t^{d'}\alpha(Mg>t)$ by $\|Mg\|_{d'}^{d'(\theta-1)}$. The second
follows from the weak type $(1,1)$ estimate on these disjoint sets
and interpolation. This proof works for internal labels and countably
many roots.

If $d>a$ then $\theta>1$. Write $\gamma_v=C/|I_v|$ with $C$ fixed
within each tree. Put $M_0=\sup_v\gamma_v m_v^{Q-\theta}\le T$,
and assume $M_0<\infty$. Split the descendant lengths at
$R=Cm_v^{Q-\theta}/M_0\le |I_v|$. At length $r\ge R$ the sum is
at most $Cm_v^Q/r$. For $r<R$, each $m_u\le(M_0r/C)^{1/(Q-\theta)}$, so the
sum at that length is at most
\[
 M_0 m_v(M_0r/C)^{(\theta-1)/(Q-\theta)} .
\]
The two geometric series are $O_{a,d}(M_0m_v^\theta)$, proving the first
line of \eqref{eq:fulltrace} since $Q-\theta=Q/d$.

Suppose now $0<d<a$. Let $\beta=d(a-1)/(a-d)$. Along each path,
\[
 Hz(i)\le W(i)^{1/Q}
            \left(\sum_{v:\,i\succ v}\frac{z_v^a}{m_v}\right)^{1/a}.
\]
Integrate by H\"older, using $1/d=1/(Q\beta)+1/a$, then interchange
the sums. This gives the required upper bound even for $d<1$.
For the reverse work first with a finite truncation. Put
$\Delta_v=\gamma_v m_v^{Q-1}$, let $W_v$ be the sum of the increments
from the root through $v$, and put $\xi=(a-1)/(a-d)$. Use
\[
 z_v=\gamma_v^{-1/Q}\Delta_v W_v^{\xi-1}.
\]
For any $t>0$, along a path
$\sum_v\Delta_v W_v^{t-1}\asymp_t W(i)^t$. This follows by comparing
each term to $W_v^t-(W_v-\Delta_v)^t$, including when $0<t<1$.
Thus $Hz(i)\asymp W(i)^\xi$ and
\[
 \sum_v z_v^a=\sum_v m_v\Delta_v W_v^{a(\xi-1)}
      \asymp \sum_i\alpha_i W(i)^\beta,
 \qquad a(\xi-1)+1=\xi d=\beta .
\]
Writing $S=\sum_i\alpha_i W(i)^\beta$, the quotient to power $Q$
is thus bounded below by a constant times $S^{Q(1/d-1/a)}=S^{1/\beta}$.
Increase the finite label set to the forest. The masses and potentials
increase, so monotone convergence proves the assertion.
\end{proof}

\begin{proof}[Proof of Theorem~\ref{thm:one}]
At a single width every label is terminal at the same depth.
For $p\le2$, raise the tree test to power $p-1$ to compute $B_{p,b}^p$
and use $(2-p')(p-1)=p-2$. For $p\ge2$ the power is one.
This gives \eqref{eq:one} and \eqref{eq:off}.
\end{proof}

\subsection{Regular and irregular directions}
For a $\sigma$-regular probability measure, $0<\sigma\le1$, the diagonal
result gives
\begin{equation}\label{eq:regular}
 B_p(h)\asymp
 \begin{cases}
 h^{1-2/p},&1<p<1+\sigma,\\
 h^{1-2/p}L(h)^{1/p'},&p=1+\sigma,\\
 h^{(\sigma-1)/p},&p>1+\sigma,\quad\sigma<1,\\
 L(h)^{1/p},&p>2,\quad\sigma=1 .
 \end{cases}
\end{equation}
Indeed $C_q(n,\mu)\asymp\sum_{j=0}^n(4^{-j})^{\sigma(q-1)-1}$.
For the upper bound use the largest cell mass at each scale and sum
the other mass factor inside the testing interval. For the lower bound
test at the root. At most $O(r^{-\sigma})$ length-$r$ cells have positive
mass by packing disjoint balls on the support, so H\"older gives
$\sum_{|I|=r}\mu(I)^q\gtrsim r^{\sigma(q-1)}$. The upper estimates
only need upper growth. The common-centre conclusion also has a sharp
range. For $p>2$ and Lebesgue directions the map averaging only on
$T_h(s;0,0)$ has bounded $L^p$ norm uniformly in $h$. In fact for
$q=p'<2$ Lemma~\ref{lem:band} applied to $g\,ds$ and H\"older on each
cell bound the $q$-th power of the norm of the adjoint of the linear average by
$C_q h^{2-q}\sum_{r\ge h}r^{q-2}=O_q(1)$ over four-adic lengths.
The unrestricted norm in \eqref{eq:regular} grows. Similarly, when $b>p$,
\begin{equation}\label{eq:regularoff}
 B_{p,b}(h)\asymp\max(h^{1-2/p},h^{\sigma/b-1/p})
\end{equation}
by maximising a power over the available lengths in \eqref{eq:off}.

For contrast take $0<\sigma<1$, $d\mu(s)=\sigma s^{\sigma-1}\,ds$,
$p=1+\sigma$, $q=p'$. Its concentration function is comparable to
$r^\sigma$, just as for a regular measure. But
$\mu(I)\lesssim_\sigma r(s+r)^{\sigma-1}$ for $s\in I$, $r=|I|$, by
separating $s<2r$ and $s\ge2r$. Hence for a cell $J$ of length $R$,
\begin{align*}
 \sum_{I\subseteq J}\frac{\mu(I)^q}{|I|}
 &\lesssim_\sigma\int_J\sum_{r\le R}
      \left(\frac r{s+r}\right)^{(1-\sigma)/\sigma}\,d\mu(s)\\
 &\lesssim_\sigma\int_J(1+\log^+(R/s))\,d\mu(s)
 \lesssim_\sigma \mu(J).
\end{align*}
Lengths in the sum are four-adic. The logarithm vanishes almost everywhere
unless $J$ starts at zero, when its integral is $R^\sigma/\sigma$.
The root term gives the reverse constant bound. Thus $B_p(h)\asymp
h^{1-2/p}$. Theorem~\ref{thm:radon} will also distinguish these measures
by strong boundedness of the full line transform.

\begin{prop}
Fix\label{prop:spectrum} $0<\sigma<1$, $p=1+\sigma$ and $q=p'$. For each $\lambda\ge0$
there is a singular probability measure $\mu_\lambda$ of exact dimension
$\sigma$ with $\sup_s\mu_\lambda(B(s,u))\asymp u^\sigma$ and
\begin{equation}\label{eq:intermediate}
 B_p(4^{-n})\asymp (4^{-n})^{1-2/p}
   \left(\sum_{k=0}^n(1+k)^{-\lambda/\sigma}\right)^{1/q}.
\end{equation}
Thus the extra factor can be any power of $1+n$ from zero to $1/q$,
or $(1+\log(1+n))^{1/q}$ at $\lambda=\sigma$.
\end{prop}
\begin{proof}
Choose $K\ge1$ so large that the increments of
$\sigma k+\lambda\log_4(1+k/K)$ are at most one. Let $b_k$ be its
integer part. Starting with unit mass, use all four children with equal
weights if $b_k-b_{k-1}=1$, and just the left child otherwise. For this
measure $\nu$, every occupied cell at depth $k$ has mass
\[
 4^{-b_k}\asymp 4^{-k\sigma}(1+k)^{-\lambda}.
\]
There are no atoms. The occupied cells have total length tending to zero.
A ball of radius $4^{-k}$ about a typical point contains its cell up to
endpoints and meets a bounded number of cells of that level. Thus the
limit of $\log\nu(B(s,u))/\log u$ is $\sigma$ almost everywhere.

Put a rescaled copy of $\nu$ in each $J_j=[4^{-j},2\cdot4^{-j})$,
$j\ge1$, giving it mass $c4^{-j\sigma}$ with $c$ normalising the sum.
The resulting measure is still singular and exact dimensional, as each
copy is isolated from the others. Cells $[0,4^{-l})$ have mass comparable
to $4^{-l\sigma}$, and every cell of positive mass is either one of these
or contained in a copy. The stated concentration follows by covering a
ball by a bounded number of comparable cells and testing at zero.

To compute the diagonal test, write the contribution of a cell $I$ as
$\mu_\lambda(I)\cdot\mu_\lambda(I)^{1/\sigma}/|I|$. In a copy the second
factor at relative depth $k$ is comparable to $(1+k)^{-\lambda/\sigma}$.
Inside any testing cell contained in a copy, summing first by level
therefore gives at most its mass times the sum in \eqref{eq:intermediate}.
For a testing cell starting at zero sum the contributions of entire
copies this way. The remaining cells starting at zero have geometrically
decreasing masses and bounded second factor. Conversely the whole first
copy tests all relative depths up to $n-1$, which suffices for $n\ge1$.
The root handles $n=0$. Apply \eqref{eq:one}.
\end{proof}

\section{Taking the supremum over widths}\label{sec:max}
We prove Theorem~\ref{thm:maximum}. The lower bound follows by taking
one width at a time. For the upper bound assume the right side of
\eqref{eq:maximum} is one. At each four-adic width $h_n=4^{-n}$ use the
weight $v_n=\sup_{h_n/4<h\le h_n}v(h)$. By rounding, $v_nB_{p,b}(h_n)
\lesssim1$. The continuous supremum is measurable, since it is a
supremum of lower semicontinuous functions of the slope. It is enough
to estimate the maximum over a finite initial set of the discrete widths.

Let $E_n$ be the measurable partition given by a maximising index, breaking
ties by the first index. The $b$-th power of the output norm is the integral
of $|\K_h f(s)|^b$ against the graph measure
\[
 \sum_n v_n^b\,(\ind_{E_n}\mu)\otimes\delta_{h_n}.
\]
If $p<2$, each width has its own tree. For $b\ge p$ the tests in
\eqref{eq:fulltrace} are suprema over the individual trees. Each
restricted norm is bounded by its unrestricted counterpart. In fact in
this range the maximum can be replaced by the $\ell^b$ norm over
four-adic widths with weights $v_n$.

If $p\ge2$ and $b>p$, at a cell $I$ of depth $j$ the graph mass below
$I$ is at most
$\mu(I)\sup_{n\ge j}v_n^b$ by disjointness. The single-cell test is
therefore bounded using \eqref{eq:off}. It remains to consider $p=b\ge2$.

\subsection{The quadratic diagonal}
Write $A_n=C_2(n,\mu)$, which is positive and nondecreasing. By
\eqref{eq:one} we may increase the graph weights $v_n^p$ to $A_n^{-1}$
up to a constant. We check the adjoint quadratic estimate of this graph
directly. For $g_n\ge0$ on $E_n$ we need
\begin{equation}\label{eq:graph}
 \sum_I\frac{1}{|I|}\left(\sum_{n\ge\operatorname{lev}(I)}
   \int_{I\cap E_n}g_n\,\frac{d\mu}{A_n}\right)^2
 \lesssim\sum_n\int_{E_n}g_n^2\,\frac{d\mu}{A_n}.
\end{equation}
Here $\operatorname{lev}(I)$ is the depth of $I$. Group indices by
$\mathcal N_k=\{n\mid 2^k\le A_n<2^{k+1}\}$ within the finite
truncation and, for nonempty groups, put
\[
 N_k=\max\mathcal N_k,\quad
 G_k=\sum_{n\in\mathcal N_k}\ind_{E_n}g_n/A_n,\quad
 x_k^2=\sum_{n\in\mathcal N_k}\int_{E_n}g_n^2\,d\mu/A_n .
\]
Disjointness gives $\|G_k\|_{L^2(\mu)}^2\le2^{-k}x_k^2$.
In the cross term for $k\le l$ only cells of depth at most $N_k$
occur. Drop the other restrictions by positivity. The fixed-depth
estimate \eqref{eq:generaltest} at $a=d=2$ yields
\[
 \sum_{I\in\D_{N_k}}\frac{(\int_I G_l\,d\mu)^2}{|I|}
   \lesssim A_{N_k}\|G_l\|_2^2\lesssim 2^{k-l}x_l^2.
\]
Using this also for $l=k$, Cauchy--Schwarz bounds the cross term by
$C2^{(k-l)/2}x_kx_l$. Summing gives \eqref{eq:graph}. Theorem~\ref{thm:trace}
and monotone convergence prove the upper bound. The same argument
bounds $\sup_n v_n\A_{h_n}$.

\subsection{A counterexample with power weights}\label{sec:counter}
Let $0<b<p$ and choose $r>p$ finite with $1/r>2/p-1$. Take
$h_j=4^{-j}$ for $j\ge1$. Give $I_j=[h_j,2h_j)$ uniform mass
$m_j=c h_j^{b(1/p-1/r)}$, where $c$ normalises the sum to one.
Denote the component measure by $\mu_j$ and their sum by $\mu$.
For $h\ge h_j$ the trivial estimate gives
\[
 h^{1/r}B_{p,b}(h;\mu_j)\lesssim(h_j/h)^{1/p-1/r}.
\]
For $h<h_j$ the change $(x,y)\mapsto(x,(y-h_jx)/h_j)$ rescales the
slope interval to $[0,1]$. With $t=h/h_j$ we obtain
\[
 h^{1/r}B_{p,b}(h;\mu_j)
 =h^{1/r}m_j^{1/b}h_j^{-1/p} B_{p,b}(t;ds)
 \lesssim t^{1/r}B_{p,p}(t;ds).
\]
By \eqref{eq:regular} with $\sigma=1$ the last expression decays like
a positive power of $t$, allowing a logarithm. Summation of the
$b$-th powers on both sides of $h_j=h$ gives
$\sup_h h^{1/r}B_{p,b}(h;\mu)<\infty$.

Let $f_N$ be the maximum, for $j\le N$, of $h_j^{-1/p}$ times the
indicator of the centred tube of slope $3h_j/2$ and width $h_j$.
Its $p$-cost is at most $4N$. On $I_j$ we have
$h_j^{1/r}\K_{h_j}f_N\gtrsim m_j^{-1/b}$ for $j\le N$.
The weighted maximum has norm at least a constant times $N^{1/b}$,
proving the failure claimed in Theorem~\ref{thm:maximum}, even if
only the widths $h_j$ are used. Also $\X_0 f_N(s,t)\ge h_j^{-1/p}$
for $s\in I_j$, $|t|\le h_j/2$. Thus off the scaling line for $b<p$
one cannot generally replace the maximal norm in \eqref{eq:radon}
by the supremum of the individual norms.

\section{From tube norms to transverse integrability}\label{sec:rad}
We prove Theorem~\ref{thm:radon}. For every $b>0$ the elementary
bounds are
\[
 \sup_h h^{1/r}B_{p,b}(h)
 \le\left\|\sup_h h^{1/r}\K_h\right\|_{L^p\to L^b(\mu)}
 \lesssim_r\|\X\|_{L^p\to L^b(\mu;L^{r,p})}.
\]
Indeed $\K_h f(s)\le(2h)^{-1}\int_0^{2h}\X f(s,\cdot)^*(t)\,dt$,
and H\"older in $dt/t$ gives the second bound.
The reverse estimate uses different arguments on and off the scaling line.

\begin{prop}\label{prop:density}
Suppose $1<p<r<\infty$, $1/r>2/p-1$, and $0<b<\infty$.
Write $\alpha=1-p/r$.
The $p$-th powers of the norms of
$\X:L^p\to L^b(\mu;L^{r,p})$ and
$\X_0:L^p\to L^b(\mu;L^{r,\infty})$ are comparable to $D_{\alpha,b}(\mu)$.
The same holds for the norm of $\sup_h h^{1/r}\K_h$ into $L^b(\mu)$.
\end{prop}

\begin{proof}
For a function $g$ on the line, $1<r<\infty$, its $L^{r,p}$ norm is
comparable to the $\ell^p$ norm over $h=4^{-n}$, $n\in\mathbb Z$, of
\[
 h^{1/r}(2h)^{-1}\int_0^{2h}g^*(v)\,dv .
\]
For the lower estimate use monotonicity of $g^*$. For the upper estimate
split the integral into geometric intervals and sum the resulting
convolution with ratio $4^{-(1-1/r)}$. The same holds for the weak
norm with the supremum in place of $\ell^p$. For $g=\X f(s,\cdot)$ the
terms with $h>1$ contribute at most $C\|f\|_p$ by \eqref{eq:slice}.
After integration in $s$, the $p$-cost of this tail is bounded by
$C\mu([0,1])^{p/b}\|f\|_p^p$, covered by the root in both cases.

Write $h_n=4^{-n}$ and $I_j(s)$ for the cell containing $s$ at level $j$.
For $0\le n\le N$ choose a representative giving half the supremum of
$\A_{h_n}f$ in each cell. By Theorem~\ref{thm:model} there are $z_v\ge0$
with $\sum_v z_v^a\lesssim\|f\|_p^p$ such that
$\A_{h_n} f(s)^{p/a}\lesssim Hz(I_n(s))$, with the path interpreted
in the corresponding tree. We claim that
\begin{equation}\label{eq:densitypath}
 \sum_{n=0}^N h_n^{p/r}\A_{h_n} f(s)^p
 \lesssim\sum_{j=0}^N 4^{j\alpha} y_{I_j(s)},\qquad
 \sum_I y_I\lesssim\|f\|_p^p.
\end{equation}
For $p\ge2$, the square root of the $n$-th summand is at most a
constant times
\[
 \sum_{j\le n}4^{-(n-j)p/(2r)}4^{j\alpha/2}z_{I_j(s)}.
\]
Apply the $\ell^2$ convolution inequality and put $y_I=z_I^2$.
For $p<2$, the $p$-th root is bounded by a constant times
\begin{equation}\label{eq:pathlow}
 \sum_{j\le n}4^{-(n-j)(1/r+1-2/p)}
           4^{j\alpha/p}z_{I_j(s),n}.
\end{equation}
Apply weighted H\"older to the geometric sum, using $1/r+1-2/p>0$.
Raise to power $p$ and sum with $y_I=\sum_{n\ge\operatorname{lev}(I)}
z_{I,n}^p$. This proves \eqref{eq:densitypath}.

For $b\ge p$, take the $L^{b/p}$ norm of the right side by the triangle
inequality. For $b<p$ bound it almost everywhere by
$M_\alpha\mu(s)\sum_{I\ni s}y_I/\mu(I)$ and use H\"older, since the
second factor has integral at most $\sum_I y_I$. The upper bound follows
by monotone convergence. It also bounds the weighted Kakeya maximum by
rearrangement.

For the reverse, for any finite collection of cells choose
\begin{equation}\label{eq:celltest}
 f=\max_I (y_I/|I|)^{1/p}\ind_{T_{|I|}(s_I;0,0)},
\end{equation}
where $s_I$ is the midpoint of $I$. Then $\|f\|_p^p\le4\sum_I y_I$ and
on $I$ both outputs to the power $p$ are at least a constant times
$|I|^{-\alpha}y_I$. Indeed every line of slope in $I$ and offset
$|t|\le |I|/2$ stays in the tube for $|x|\le1$. One cell suffices
for $b\ge p$.

For $b<p$ truncate to depth $N$, write $\beta=b/(p-b)$,
$D_I=\mu(I)/|I|^\alpha$, and let $M_N$ be the truncated maximal density.
Mark the root and recursively the first descendants where $D_I^\beta$
has at least doubled. Put $y_I=\mu(I)D_I^\beta$ at marked cells. Then
\begin{equation}\label{eq:stopping}
 \sum_{I\ {\rm marked}}y_I\le2\int M_N^\beta\,d\mu,\qquad
 \sup_{I\ni s,\ I\ {\rm marked}}|I|^{-\alpha}y_I
     \ge 2^{-p/b}M_N(s)^{1+\beta}.
\end{equation}
Indeed the marked powers sum geometrically on each path to at most
$2M_N^\beta$, and the last is at least $M_N^\beta/2$.
Since $(1+\beta)b/p=\beta$, the quotient to power $p$ controls
$\|M_N\|_{L^\beta(\mu)}$. Pass to the limit.
\end{proof}

\begin{proof}[Proof of Theorem~\ref{thm:radon}]
For $1/r>2/p-1$ apply Proposition~\ref{prop:density} and, when
$b\ge p$, Theorem~\ref{thm:maximum}. If $1/r<2/p-1$, a disc of
radius $h$ makes even the supremum of the individual norms and
the weak transverse norm infinite as $h\downarrow0$, since the
ratios are bounded below by a constant times $h^{1+1/r-2/p}$.

On the scaling line $p<2$, $\alpha=p-1$. The geometric factor in
\eqref{eq:pathlow} is one. Take the $\ell^p$ norm in $n$ by Minkowski
to get
\begin{equation}\label{eq:scalepath}
 \left(\sum_{n=0}^N h_n^{p/r}\A_{h_n} f(s)^p\right)^{1/p}
 \lesssim\sum_{j=0}^N 4^{j/p'}
          \left(\sum_{n=j}^N z_{I_j(s),n}^p\right)^{1/p}.
\end{equation}
This is a single Hardy operator with weights $1/|I|$ in the energy
and input of $\ell^p$ norm $O(\|f\|_p)$. Its norm into $L^b(\mu)$ is
comparable to $h_N^{1/r} B_{p,b}(h_N)$ by Theorem~\ref{thm:trace},
since multiplying the depth-$N$ operator by $h_N^{1/r}$ cancels
$h_N^{(2-p')/p'}$. This argument uses no triangle inequality in
$L^b(\mu)$. Include the tail $h>1$ as before and let $N$ increase.

For the reverse estimate choose levels on a single depth-$N$ tree.
By Theorem~\ref{thm:model} they are realised by centred tubes up to a
constant in the cost. If a representative attains level $u$, integration
of $\X_0 f$ over $[-2h_N,2h_N]$ at every slope of its cell gives at
least $2h_N u$. Since $\int_B |g|\le r'|B|^{1-1/r}\|g\|_{r,\infty}$,
the weak norm is $\gtrsim_r h_N^{1/r}u$. Taking the supremum over
levels as in Theorem~\ref{thm:trace} gives
the lower estimate. Finally apply the strong transverse estimate for $\X_0\le\X$
to $f(Lx,Ly)$. With $C$ the strong norm of $\X_0$ this gives
\[
 \left\|\int_{-L}^{L}|f(x,sx+t)|\,dx\right\|_{L^b(\mu;L^{r,p})}
 \le 2C L^{1+1/r-2/p}\|f\|_p .
\]
The exponent of $L$ is zero. Monotone convergence as $L\to\infty$ gives
the full line bound.
\end{proof}

\begin{cor}
For $1<p<2$, $1/r=2/p-1$, let $q=p'$ and put\label{cor:full}
$W_q(s)=\sum_{I\ni s}\mu(I)^{q-1}/|I|$ over all four-adic cells.
Then
\[
 \|\mathcal R\|_{L^p\to L^b(\mu;L^{r,p})}^{q}\asymp
 \begin{cases}
  \displaystyle\sup_I\mu(I)^{q/b}/|I|,& b>p,\\
  \displaystyle\sup_n C_q(n,\mu),& b=p,\\
  \displaystyle\|W_q\|_{L^{b(p-1)/(p-b)}(\mu)},& 0<b<p .
 \end{cases}
\]
\end{cor}
\begin{proof}
Use the single-width comparison on the scaling line in
Theorem~\ref{thm:radon} and apply Theorem~\ref{thm:trace}.
The factor $h^{q/r}$ cancels $h^{2-q}$ and the partial potentials increase.
\end{proof}

\section{The exceptional corner}\label{sec:end}
Fix $0<\sigma<1$, $p=1+\sigma$ and $r=p/(1-\sigma)$. At this point
the series in the diagonal trace test can grow by a full factor of the
depth. For characteristic functions the geometry allows a different
summation, with no loss even for whole lines.

\subsection{A second moment at two transverse lengths}
We keep the dependence on the growth exponent explicit.
Suppose $\mu(B(s,t))\le A t^\sigma$ on the support for all $t>0$.
Then $\mu([0,1])\le A$. For the regular probabilities in
Theorem~\ref{thm:uniform} take $A=\max(C,1)$. Write $\varepsilon=1-\sigma$.
Layer cake gives, for $U,V>0$,
\begin{equation}\label{eq:frost}
 \int\min(U,V/|s-t|)\,d\mu(t)
 =\int_0^U\mu(B(s,V/u))\,du\le (A/\varepsilon)V^\sigma U^\varepsilon .
\end{equation}
The diagonal is null. This truncated integral replaces a count of
separated directions.

Fix a Borel set $E$ of finite area. For a length $h>0$ take any
measurable family of offset sets $B_{s,h}$ of measure $h$. Put
\[
 E_{s,h}=E\cap\{(x,y)\mid y-sx\in B_{s,h}\},\qquad m_{s,h}=|E_{s,h}|,
\]
\[
 F_h=\int (m_{s,h}/h^2)^\sigma\ind_{E_{s,h}}\,d\mu(s),
 \qquad D_h=\int F_h=\int m_{s,h}^p h^{-2\sigma}\,d\mu(s).
\]
These are finite, and $F_h$ is bounded and supported on $E$.

\begin{lem}\label{lem:twolengths}
For $0<h\le k$, with arbitrary choices of the two families,
\begin{equation}\label{eq:twolengths}
 \int F_h F_k\le \frac{A}{\varepsilon}
     (h/k)^{\sigma \varepsilon/p}(D_h+D_k).
\end{equation}
\end{lem}
\begin{proof}
Write $m=m_{s,h}$ and $M=m_{t,k}$. For distinct slopes the change
to the two offsets has Jacobian $|s-t|$, so
\begin{equation}\label{eq:twostrips}
 |E_{s,h}\cap E_{t,k}|\le\min(m,M,hk/|s-t|).
\end{equation}
Split the double integral at $M=\lambda m$, where $\lambda>0$.
For $M\le\lambda m$ hold $s$ fixed. By \eqref{eq:frost},
\[
 \int_{M\le\lambda m}(M/k^2)^\sigma |E_{s,h}\cap E_{t,k}|\,d\mu(t)
 \le \frac A \varepsilon (\lambda m/k^2)^\sigma(hk)^\sigma m^\varepsilon
 =\frac A \varepsilon \lambda^\sigma(h/k)^\sigma m .
\]
For $M>\lambda m$ hold $t$ fixed. Here $m\le M/\lambda$ bounds both
the weight and the intersection, giving
\[
 \int_{m<M/\lambda}(m/h^2)^\sigma |E_{s,h}\cap E_{t,k}|\,d\mu(s)
 \le \frac A \varepsilon \left(\frac{M}{\lambda h^2}\right)^\sigma
       (hk)^\sigma(M/\lambda)^\varepsilon
 =\frac A \varepsilon \lambda^{-1}(k/h)^\sigma M .
\]
Terms with zero mass vanish. Restoring the other weight and integrating
gives the two coefficients times $D_h$ and $D_k$, respectively.
Taking $\lambda=(k/h)^{2\sigma/p}$ equates the coefficients since
$\sigma-2\sigma^2/p=2\sigma/p-\sigma=\sigma\varepsilon/p$.
\end{proof}

The exponent $\sigma\varepsilon/p$ in \eqref{eq:twolengths} is sharp,
even for sets of offsets maximising the captured area. Fix a
$\sigma$-regular probability with support $S$. Take $k=1$, $0<h<1/2$,
and let $E$ consist of the points with $0\le x\le1/4$ such that
\[
 \operatorname{dist}(y,xS)\le h/2\qquad\text{or}\qquad
 0\le y\le h^{1/r}/4 .
\]
The first part has area $O(h^{1-\sigma})$ by covering $S$ at scale
$h$, so $|E|\asymp h^{1/r}$. For every $s\in S$, centred offset
intervals of lengths $h$ and one give $m_{s,h}=h/4$ and $m_{s,1}=|E|$.
These are maximal by the horizontal length and total area, respectively.
Thus $D_h\asymp D_1\asymp h^{1-\sigma}$ and $F_1=|E|^\sigma\ind_E$,
so $\int F_hF_1\asymp h^{\sigma/r}D_h$.

\begin{proof}[Proof of \eqref{eq:corner} and the upper bound in \eqref{eq:uniformR}]
Write $g_s=\mathcal R f(s,\cdot)$. For $h>0$ set
\[
 G_s(h)=\int_0^h g_s^*(u)\,du=\sup_{|B|=h}\int_B g_s .
\]
First let $f=\ind_E$. For finitely many lengths $h=4^j$,
$j\in\mathbb Z$, choose $B_{s,h}$ with $m_{s,h}\ge G_s(h)/2$.
For each $h$ enumerate finite unions of rational intervals of total
length $h$ and take the first qualifying one. These suffice by regularity
and absolute continuity of the integral, as $\|g_s\|_1=|E|$ by Fubini.
Thus the supremum is measurable and the chosen family is jointly
measurable in slope and offset.

Let $D=\sum_h D_h$. Since $\sum_h F_h$ is supported on $E$,
Cauchy--Schwarz and Lemma~\ref{lem:twolengths} give
\[
 D^2\le |E|\int\Big(\sum_h F_h\Big)^2
 \lesssim |E|\frac A \varepsilon D\sum_{j\ge0}4^{-j\sigma \varepsilon/p}
 \lesssim \frac{A}{\sigma \varepsilon^2}|E|D .
\]
The constants here and in the rest of this proof are absolute. Divide
if $D>0$, exhaust the lengths and compare $G_s(h)$ with $G_s(4^j)$ on
$4^{j-1}<h\le4^j$. This proves
\begin{equation}\label{eq:averagedcorner}
 \int\!\int_0^\infty G_s(h)^p h^{-2\sigma}\,\frac{dh}{h}\,d\mu(s)
 \lesssim \frac{A}{\sigma \varepsilon^2}\|f\|_{p,1}^p .
\end{equation}
For bounded $f$ of bounded support apply layer cake to $|f|$.
The supremum defining $G_s(h)$ is subadditive under integration.
Minkowski on the product space in \eqref{eq:averagedcorner} and
$p\int_0^\infty|\{|f|>t\}|^{1/p}dt=\|f\|_{p,1}$ give the same estimate.

To recover a uniform bound near $\sigma=0$ we need to gain a factor
$\sigma$. Since $g_s^*(h)\le G_s(h)/h$ and $p/r=\varepsilon$,
\begin{align}
 \|g_s\|_{r,p}^p
 &=\int_0^\infty g_s^*(h)^p h^{-\sigma}\,dh \notag\\
 &\le\frac1p\int_0^\infty h^{-2\sigma}\,d(G_s(h)^p)
 \le\frac{2\sigma}{p}\int_0^\infty G_s(h)^p h^{-2\sigma}\,\frac{dh}{h}.
 \label{eq:parts}
\end{align}
Indeed $G_s'=g_s^*$ almost everywhere and
$(g_s^*)^\sigma\le(G_s/h)^\sigma$. Integrate first with a positive
lower cutoff, whose boundary term is nonpositive. The term at
infinity vanishes since $G_s$ is bounded.
By \eqref{eq:averagedcorner}, integrating the left side against $\mu$
gives $O(A\varepsilon^{-2}\|f\|_{p,1}^p)$. Increasing truncations remove
the restrictions on $|f|$ by monotone convergence of distribution functions.

Finally $\|g\|_{r,\infty}^p\le \varepsilon\|g\|_{r,p}^p$, by integrating up to
each length and using monotonicity of $g^*$. Hence for $p\le v\le\infty$
\[
 \|g\|_{r,v}\le
 \|g\|_{r,\infty}^{1-p/v}\|g\|_{r,p}^{p/v}
 \le \varepsilon^{1/p-1/v}\|g\|_{r,p}.
\]
Consequently the $p$-th power of the norm with outer exponent $p$
is $O(A\varepsilon^{-1-p/v})$.

Assume the density test is finite, as we may for the upper bound.
For $b\ge p$ take $w\ge0$ in the unit ball of $L^{(b/p)'}(\mu)$.
Then $(w\mu)(I)\le\mu(I)^{p/b}\le D_{\sigma,b}(\mu)|I|^\sigma$.
A ball is covered by a bounded number of comparable cells, so apply
the preceding bound to $w\mu$ and take the supremum in $w$.
For $b<p$ put $M=M_\sigma\mu$ and $d\nu=d\mu/M$.
Then $\nu(I)\le |I|^\sigma$ for every cell. H\"older gives
\[
 \|H\|_{L^b(\mu)}^p
 \le \|H\|_{L^p(\nu)}^p\|M\|_{L^{b/(p-b)}(\mu)} .
\]
Use this with $H(s)=\|g_s\|_{r,v}$ to finish the upper estimate.
\end{proof}

\begin{proof}[Lower bound in \eqref{eq:uniformR}]
One test at a suitable scale for the full set of directions will be
placed inside each selected slope cell. Let $n=\lceil1/\varepsilon\rceil$
and $H=4^{-n}$. For the $4^n$ midpoints at width $H$ the capacity is
$O(1/n)$ by \eqref{eq:tree}. Lemma~\ref{lem:placement} gives a union
$E_*$ of tubes, of area $O(\varepsilon)$, with $|x|\le1$ and intercepts
bounded by 16. For every slope in $[0,1]$, $\X_0\ind_{E_*}\ge1/2$ on
an offset interval of length $H$, by using $|x|\le1/2$ and offsets
within $H/2$ of the relevant intercept. Also $H^\varepsilon\ge1/16$.

For any finite list of cells with positive numbers $y_I$ let $a_I$ be
the left endpoint of $I$ and $L_I=\tau(y_I/|I|)^{1/2}$, with $\tau>0$
so small that $L_I\le1/20$ for all of them. Take $E$ to be the union
of the images of $E_*$ under
\[
 (x,y)\longmapsto (L_I x,L_I(a_I x+|I|y)).
\]
Thus $|E|\lesssim\varepsilon\tau^2\sum_I y_I$. For $s\in I$ the
corresponding slope before the map is $(s-a_I)/|I|$. The interval of
offsets now has length $L_I|I|H$ and lies in $[-1,1]$. On it the
output is at least $L_I/2$. Hence
\begin{align*}
 \|\X_0\ind_E(s,\cdot)\|_{L^{r,v}([-1,1])}^p
 &\ge (L_I/2)^p(r/v)^{p/v}(L_I |I|H)^\varepsilon\\
 &\gtrsim \varepsilon^{-p/v}\tau^2 y_I |I|^{-\sigma}.
\end{align*}
We used $p+\varepsilon=2$ and $(p/v)^{p/v}\gtrsim1$, with the limiting
factor one at $v=\infty$. Since $\|\ind_E\|_{p,1}^p=p^p|E|$, testing
one cell proves the result for $b\ge p$.

For $b<p$ take the marked cells and weights of \eqref{eq:stopping}
with $\alpha=\sigma$. The argument there uses only the densities.
Since $2^{-p/b}\ge1/4$ for $b\ge1$, taking the quotient and letting
$N\to\infty$ gives the asserted constants.
\end{proof}

\begin{cor}\label{cor:hyper}
Let $d\ge2$, $s\in[0,1]^{d-1}$ and
$R_d f(s,t)=\int_{[-1,1]^{d-1}}|f(x,s\cdot x+t)|\,dx$.
For any probability measure with $\mu(B(s,u))\le A u^\sigma$
for $u>0$ and $s\in\supp\mu$, and $p\le v\le\infty$,
\[
 \|R_d f\|_{L^p(\mu;L^{r,v})}^p
 \lesssim_d A(1-\sigma)^{-1-p/v}\|f\|_{L^{p,1}(\R^d)}^p .
\]
\end{cor}
\begin{proof}
Restrict $E$ to the slab $x\in[-1,1]^{d-1}$. For slopes $s,t$ choose
a coordinate with $|s_j-t_j|\ge |s-t|/\sqrt{d-1}$. Holding the other
$d-2$ coordinates fixed gives \eqref{eq:twostrips} with $hk$ replaced
by $2^{d-2}\sqrt{d-1}\,hk$ after integration. Apply the same argument
through \eqref{eq:parts} and the ensuing Lorentz bound.
\end{proof}

Oberlin \cite[Theorem 2]{Ob06} treated thickened hyperplanes with
normals on a bi-Lipschitz curve and auxiliary exponents below the growth
dimension. Sharpness here over all admissible measures follows by
taking $s=(s_1,0,\ldots,0)$ and tensoring planar tests with
$\ind_{[-1,1]^{d-2}}$ in the unused coordinates.

\subsection{Restricted input at one or many widths}
Write $\eta_h(B)=\eta(B\times(h/4,h])$ for $h=4^{-n}$, $n\ge0$.
\begin{thm}\label{thm:restrictedjoint}
For $p=1+\sigma$, $0<\sigma<1$ and $p\le b<\infty$ let
$\mathcal B_1$ be the norm in Theorem~\ref{thm:trace} with
$L^{p,1}$ input. Then with absolute constants
\begin{equation}\label{eq:restrictedjoint}
 J\lesssim\mathcal B_1^p\lesssim \frac{J}{\sigma(1-\sigma)^2},
 \qquad J=\sup_{h,\,|I|\ge h}
       h^{\sigma-1}|I|^{-\sigma}\eta_h(I)^{p/b}.
\end{equation}
The cells are four-adic. The upper factor is sharp over joint measures
already for $b=p$. The assertions hold also for $\A$.
\end{thm}
\begin{proof}
For necessity use $|x|\le L=h/|I|$, $|y-s_I x|\le h$ with $s_I$ the
midpoint. On the indicated block the tube average of this indicator is
$\gtrsim L$, and $L^p/(hL)=h^{\sigma-1}|I|^{-\sigma}$.
For sufficiency, dualise the $L^{b/p}$ norm of the $p$-th power as
above. Multiplying $\eta$ by a nonnegative $L^{(b/p)'}$ unit vector
reduces to $b=p$ without increasing $J$. Round widths as before and
truncate to finitely many levels. It suffices by layer cake to treat
$f=\ind_E$.

For each $h$ move the mass of $\eta_h$ in each terminal cell to a
representative giving half the supremum of $\A_h\ind_E$ there. Multiply
this discrete measure by $h^{\sigma-1}$ to obtain $\nu_h$. Then
$\nu_h(B(s,u))\lesssim Ju^\sigma$ for $u\ge h$. At each representative
take $E_{s,h}$ to be the intersection of $E$ with a test
\eqref{eq:ribbon} giving half the value there. Define $m_{s,h},F_h,D_h$
as before Lemma~\ref{lem:twolengths}, with $\nu_h$ in place of $\mu$.
Since $p-2\sigma=1-\sigma$, the output to power $p$ is $O(\sum_h D_h)$.

In \eqref{eq:twostrips} replace $hk$ by $4hk$, using just the smaller
area at coincident slopes. Now $m\le4h$ and $M\le4k$. For $h\le k$
the first integral uses the growth of $\nu_k$ only at radii
$\ge4hk/m\ge k$. In the second take $U=\min(M/\lambda,4h)$.
Then $4hk/U\ge k\ge h$ as required for $\nu_h$, and
$U^\varepsilon\le(M/\lambda)^\varepsilon$. The proof gives
\eqref{eq:twolengths} up to an absolute factor with $A$
replaced by $J$. Summing as before \eqref{eq:averagedcorner} proves
the upper bound.

For sharpness use $\eta_h=h^{1-\sigma}\,ds$ at every four-adic width
(with mass at $h$). Then $J=1$ for $b=p$. For the set $E_*$ used above
all $h\le H/2$ give averages $\gtrsim1$ in every direction, with total
weight $\gtrsim1/(1-\sigma)$ since $H^{1-\sigma}\ge1/16$.
This costs $O(1-\sigma)$ in area.
For the other endpoint use a disc of radius $a/4$ with $a$ four-adic.
The weighted output to power $p$, divided by its area, is at least
a constant times $\sum_{a\le h\le1}(a/h)^{2\sigma}$, which tends to
$(1-4^{-2\sigma})^{-1}$ as $a\downarrow0$. The two tests suffice.
\end{proof}

There is a complementary geometric description for a single width.
In fact the area calculation works for several widths when the
prescribed averages are ordered in the same way as their widths.

\begin{prop}\label{prop:indicator}
For a finite list of slopes and widths let $0<u_i\le1$ satisfy
$u_i\le u_j$ whenever $h_i<h_j$. For $L=4^{-j}$, $j\ge0$, set
\[
 S_L=\{(s_i,h_i/u_i)\mid h_i\le u_i,\ L\le u_i<4L\},
 \qquad Z=\max_{u_i<h_i}h_i u_i ,
\]
using zero for the empty maximum. For $M=\K$ or $\A$ one has
\begin{equation}\label{eq:indicator}
 \inf\{|E|\mid M_{h_i}\ind_E(s_i)\ge u_i\ \forall i\}
 \asymp Z+\sum_L L^2\TubeCap(S_L)
\end{equation}
with absolute constants. There is no ordering condition at equal widths.
\end{prop}

\begin{proof}
For the lower bound $|E|\ge4Z$. On each remaining label $u_i\ge h_i$,
cut a set $Q_i$ of area $2h_i u_i$ out of the intersection of $E$ with
a witnessing test \eqref{eq:ribbon}. Put $g_i=\ind_{Q_i}/h_i$. Then
\[
 \int g_i=2u_i,\qquad
 \int g_i g_j\lesssim
 \min\{u_i/h_j,u_j/h_i,1/|s_i-s_j|\}
 \le \frac1{\max(h_i/u_i,h_j/u_j,|s_i-s_j|)} .
\]
For $h_i<h_j$ use $u_i/h_j\le\min(u_i/h_i,u_j/h_j)$, and at equal
widths take the smaller target. For $\lambda_i\ge0$,
$2\sum_i\lambda_i u_i\le |E|^{1/2}\|\sum_i\lambda_i g_i\|_2$.
By \eqref{eq:sep} and \eqref{eq:tree}, the quadratic tree cost of the
targets with widths $h_i/u_i$ rounded up is $O(|E|)$. On $[L/2,L)$
the superlevel set contains the labels of $S_L$. Integrate
Lemma~\ref{lem:layers} over these disjoint ranges to bound the sum.

For each $S_L$ use Lemma~\ref{lem:placement} on $|x|\le1$ to obtain tubes
of widths $h_i/u_i$ with union of area $O(\TubeCap(S_L))$. Dilate the
union by $4L$ about the origin. Its $i$-th tube now has horizontal
half-length at least $u_i$ and transverse half-width at least $h_i$.
Thus the required average is at least $u_i$. Among the labels with
$u_i<h_i$ choose the largest width $H$ and the largest target $U$,
which occur together by the ordering. If any such labels exist, include
$|x|\le U$, $|y|\le H+U$ at cost at most $8HU=8Z$. This gives every
remaining average. Take the union over groups.
\end{proof}

The ordering cannot simply be dropped. For a tube of width $a=4^{-2m}$
its indicator has average $u=a/h$ at the same slope for $h=4^{-j}$,
$m\le j\le2m$. Each term $u^2(h/u)$ is $a$, so the sum in
\eqref{eq:indicator} is $(m+1)a$ while the set has area $4a$.

\begin{cor}\label{prop:fixedrestricted}
Let $p=1+\sigma$, $0<\sigma<1$, and $h=4^{-n}$. For each four-adic
$h\le L\le1$ choose a union $U_L$ of cells of length $R=h/L$.
Write $S_L$ for their midpoints labelled with width $R$.
For $0<b<\infty$, with absolute constants,
\begin{equation}\label{eq:fixedsets}
 \sup_{0<|E|<\infty}\frac{\|\K_h\ind_E\|_{L^b(\mu)}^p}{|E|}
 \asymp\sup_{(U_L)}
 \frac{\|\max_L L\ind_{U_L}\|_{L^b(\mu)}^p}{\sum_L L^2\TubeCap(S_L)} .
\end{equation}
Omit the all-empty choice. For $b\ge1$ the left side is comparable to
$\|\K_h\|_{L^{p,1}\to L^b(\mu)}^p$. For $p\le b<\infty$ this simplifies to
\begin{equation}\label{eq:fixedrestricted}
 \|\K_h\|_{L^{p,1}\to L^b(\mu)}^p\asymp
 \sup_{h\le R\le1}(R/h)^{1-\sigma} B_{2,2b/p}(R;\mu)^2 ,
\end{equation}
over four-adic widths. The same bounds hold for $\A_h$.
\end{cor}
\begin{proof}
For the lower bound in \eqref{eq:fixedsets} use the preceding construction
at targets $L$. Inside the dilated tube of width $4h$, every slope
within $R/2$ of the midpoint has a tube of width $h$ over $|x|\le L$
with the same intercept. For the upper bound suppose first $|E|\ge h^2$.
Take $U_h=[0,1]$, of cost $h^2$. For $L>h$ use every $R$-cell meeting
$\{\A_h\ind_E\ge L\}$ and take one witnessing slope in each. Their
capacities agree up to constants with those for the midpoints by
\eqref{eq:tree}. Use all pairs (witness, target $L$) in one list,
including repetitions. Proposition~\ref{prop:indicator} bounds the
total cost by $O(|E|)$, and the maximum dominates $\A_h\ind_E/4$.
If $|E|<h^2$, use $\A_h\ind_E\le |E|/(4h)$ and the single choice
$U_h=[0,1]$ in the supremum.

When $b\ge1$, layer cake and Minkowski give the norm comparison.
For $b\ge p$, the $L^{b/p}$ triangle inequality shows that one
nonempty $U_L$ suffices in the supremum. By
Corollary~\ref{cor:settest} at input two and the cell reduction in
Theorem~\ref{thm:trace}, the supremum of
$\mu(U_L)^{p/b}/\TubeCap(S_L)$ equals $B_{2,2b/p}(R)^2$ up to absolute
constants. This gives \eqref{eq:fixedrestricted} since $L^{p-2}=(R/h)^{1-\sigma}$.
\end{proof}

\begin{proof}[Proof of \eqref{eq:uniformK}]
For the upper bound use $b=p$ by the probability embedding. For
$R=4^{-j}$ the diagonal test and upper growth give
$B_2(R)^2\lesssim_C\sum_{l=0}^j4^{l\varepsilon}$, so
\eqref{eq:fixedrestricted} gives the claim by geometric summation.
For the lower bound choose one slope per cell of length $h=4^{-n}$
meeting the support. There are $O_c(4^{j\sigma})$ occupied cells
at depth $j$ by packing. Hence \eqref{eq:tree} and Cauchy--Schwarz
give a lower energy bound comparable up to constants depending on
$c$ to $\sum_{j=0}^n4^{j\varepsilon}\asymp
h^{-\varepsilon}\min\{n+1,\varepsilon^{-1}\}$.
Lemma~\ref{lem:placement} realises the reciprocal area bound with
averages $\gtrsim1$ throughout the support, as in the test with $E_*$.
Rounding handles general widths.
\end{proof}

\subsection{Sharpness of the Lorentz indices and the logarithm}
Let $S=\supp\mu$ for a $\sigma$-regular probability measure.
For $0<h\le L\le1$ put
\[
 U(L,h)=\{(x,y)\mid L/2\le x\le L,\ \operatorname{dist}(y,xS)\le h\}.
\]
Covering $S$ by $O((L/h)^\sigma)$ intervals of length $h/L$ shows
\begin{equation}\label{eq:fan}
 |U(L,h)|\lesssim L^{1+\sigma} h^{1-\sigma},\qquad
 \X_0\ind_{U(L,h)}(s,t)\ge L/4\quad(s\in S,\ |t|\le h).
\end{equation}

\begin{proof}[Sharpness in Theorem~\ref{thm:corner}]
Take $h=4^{-N}$, $L_j=4^j h$ and
$f=\sum_{j=0}^N4^{-j}\ind_{U(L_j,h)}$.
The bands in $x$ are disjoint. By \eqref{eq:fan}, the cumulative
area through band $j$ is $O(h^2 4^{jp})$. On the portion of the rearrangement with value $4^{-j}$ integrate
$v^{u/p-1}4^{-ju}$ up to this cumulative area. Its contribution is
at most $(p/u)(C h^{2/p})^u$ for finite $u$, with $C$ depending only
on the lower regularity constant. Thus, also by taking suprema at infinity,
\[
 \|f\|_{p,u}\lesssim_c h^{2/p}(N+1)^{1/u}
 \quad(1\le u\le\infty).
\]
For every $s\in S$ and $|t|\le h$ we have
$\X_0 f(s,t)\ge (N+1)h/4$. Hence the weak transverse norm is at least
a constant times $(N+1)h^{1+1/r}=(N+1)h^{2/p}$. This proves failure
for every input index $u>1$, even with the outside $L^1$ norm.
The same average lower bound for the centred $h$-tube proves the
lower estimate in \eqref{eq:spectrum}. Comparable widths are equivalent
by covering.

Finally take $h_j=4^{-N-j}$, $L_j=4^{(j-N)/r}$, $1\le j\le N$,
and let $E$ be the union of $U(L_j,h_j)$. We have $h_j\le L_j\le1$,
$L_jh_j^{1/r}=4^{-2N/r}$ and
$|E|\lesssim N4^{-2Np/r}$. For every $s\in S$, the disjoint
rearrangement intervals $[h_j/2,h_j]$ give
$\|\X_0\ind_E(s,\cdot)\|_{r,v}\gtrsim N^{1/v}4^{-2N/r}$.
This rules out every $v<p$, even on sets.
\end{proof}

\begin{proof}[Proof of \eqref{eq:uniformU}]
At $h=4^{-n}$ take the representatives of Theorem~\ref{thm:trace}
with cell masses $\alpha_i$. For $q=p'$, $\sum g_i^q\alpha_i=1$,
$g_i\ge0$ and $\nu=\sum g_i\alpha_i\delta_{s_i}$, H\"older gives
\[
 \sum_{|I|=4^{-j}}\frac{\nu(I)^q}{|I|}
 \le \sum_{|I|=4^{-j}}\frac{\mu(I)^{q-1}}{|I|}
                         \sum_{s_i\in I} g_i^q\alpha_i
 \le (2A)^{q-1},\qquad 0\le j\le n .
\]
We used $\mu(I)\le2A|I|^\sigma$ and $\sigma(q-1)=1$.
Bounded overlap costs at most $C_0^q$ in Lemma~\ref{lem:band}, with $C_0$
absolute. Thus Lemmas~\ref{lem:bush}--\ref{lem:band} on the adjoint sum
give $B_p(h)\lesssim_C h^{-1/r}L(h)^{1/q}$ uniformly, also by rounding.

Normalise $\|f\|_{p,u}=1$ and split $|f|$ in decreasing order of
size at ranks $h^2$ and one, splitting ties by nonatomicity.
On the first part H\"older gives
\[
 \int_0^{h^2} f^*(w)\,dw \le
 \left(\frac{p'}{u'}\right)^{1/u'}h^{2/p'} .
\]
Divide by $4h$ to bound its tube averages. The middle part has $L^p$
norm at most $(2L(h))^{1/p-1/u}$ by H\"older in $dw/w$, so the
strong bound applies. The last part is bounded by an absolute constant
since $f^*(1)\lesssim1$. Adding in $L^p(\mu)$ gives the upper bound.

The first fan example already gives the term $h^{-1/r}L(h)^{1/u'}$.
For the other term take a radially decreasing function on the disc of
radius $h/4$, with rearrangement $w^{-1/p+(u'-1)/p'}$ up to the
area of this disc and zero afterwards. This power is nonpositive
because $u\ge p$. It gives equality in the preceding H\"older estimate
with $h^2$ replaced by the area, after normalisation. Every centred
tube contains the disc and $(u')^{1/u'}$ is absolutely bounded.
This proves the matching lower bound.
\end{proof}

For clarity, when $1\le u\le p$ set $m=\min\{L(h),\varepsilon^{-1}\}$,
$z=p'/u'$ and keep the regular probability assumptions of
Theorem~\ref{thm:uniform}, with $0<b\le p$. Then
\begin{equation}\label{eq:interpolation}
 \max\{m^{1/p},L(h)^{1/u'}\}
 \lesssim_c h^{1/r}\|\K_h\|_{L^{p,u}\to L^b(\mu)}
 \lesssim_C m^{(1-z)/p}L(h)^{1/u'} .
\end{equation}
The lower tests are the indicator in the proof of \eqref{eq:uniformK}
and the first fan. For the upper bound take $b=p$ and linearise by
choosing tubes from countably many translations. For the adjoint image
$G$ of any nonnegative unit vector of $L^{p'}(\mu)$, testing on sets
gives $\|G\|_{p',\infty}\lesssim_C h^{-1/r}m^{1/p}$ by \eqref{eq:uniformK}.
The strong bound in the proof of \eqref{eq:uniformU} gives
$\|G\|_{p'}\lesssim_C h^{-1/r}L(h)^{1/p'}$.
Pair against $|f|$ using rearrangement, H\"older and
$\|G\|_{p',u'}\le\|G\|_{p',\infty}^{1-z}\|G\|_{p'}^z$.
The bounds agree up to constants when $\varepsilon L(h)\le1$,
since $1/u'+(1-z)/p\le1/p$. At fixed $\sigma$, $m$ is bounded
independently of $h$, so \eqref{eq:interpolation} and \eqref{eq:uniformU}
complete the proof of \eqref{eq:spectrum}.

\begin{proof}[Proof of Corollary~\ref{cor:oberlin}]
For $r\le p$ on bounded offsets, \eqref{eq:slice} suffices. It also gives
$r=p$ on all offsets. There $r<p$ is impossible by testing on
$[-1,1]\times[-L,L]$ as $L\to\infty$. Suppose $r>p$.
For $b\ge p$ use Theorem~\ref{thm:radon}, the inclusion
$L^{r,p}\subset L^r$ and \eqref{eq:regular}--\eqref{eq:regularoff}.
For $b=p$ the logarithm at $p=1+\sigma$ forces strict inequality at
the corner. For $b>p$ the two powers in \eqref{eq:regularoff} give
the first two inequalities in \eqref{eq:region}, which imply the third.
For $b<p$ the estimate at $b=p$ suffices away from the exceptional
corner, since then the first and third conditions imply the second.
The failure there follows from the first example in
Theorem~\ref{thm:corner} with $u=p$.

For necessity on bounded offsets, a disc of radius $h$ gives the first
inequality, a centred $h$-tube of slope in $S$ gives the second by lower
growth, and $U(1,h)$ gives the third by \eqref{eq:fan}. More explicitly,
the output lower bounds are constant multiples of $h^{1+1/r}$,
$h^{1/r+\sigma/b}$ and $h^{1/r}$, respectively. The respective input
bounds are $O(h^{2/p})$, $O(h^{1/p})$ and $O(h^{(1-\sigma)/p})$.
These tests and the corner examples can be shrunk by the same
fixed factor to lie within any specified disc about the origin.
\end{proof}

\subsection{Smaller transverse indices for general measures}
The obstruction at $v<p$ for regular directions can disappear for a
singular measure of the same exact dimension. The following completes
the criterion for $L^{p,1}$ input. We keep $p=1+\sigma$, $r=p/(1-\sigma)$.
Write $D_I=\mu(I)/|I|^\sigma$ and $P_\tau(s)=\sum_{I\ni s}D_I^\tau$
in this subsection.

\begin{thm}\label{thm:fine}
Let $1\le v<p$, $\tau=v/(p-v)$ and $0<b<\infty$. Then
\begin{equation}\label{eq:fine}
 \|\mathcal R\|_{L^{p,1}\to L^b(\mu;L^{r,v})}^{p\tau}
 \asymp_{p,b,v}
 \begin{cases}
 D_{\sigma,b}(\mu)^\tau,& b>p,\\
 \displaystyle\sup_{\mu(J)>0}\frac1{\mu(J)}
        \sum_{I\subseteq J}\mu(I)D_I^\tau,& b=p,\\[3pt]
 \displaystyle\|P_\tau\|_{L^{b/(\tau(p-b))}(\mu)},& b<p .
 \end{cases}
\end{equation}
The same holds for $\X_0$ with offsets in $[-1,1]$.
\end{thm}

For $v=1$ the criterion agrees exactly with Corollary~\ref{cor:full}.
For $\mu_\lambda$ of Proposition~\ref{prop:spectrum} and $b=p$
the test is finite precisely when $\lambda\tau>1$. Indeed the same
summation in a copy now has terms $(1+k)^{-\lambda\tau}$, and the
cells starting at zero still have geometrically decreasing masses.
Thus any threshold $1\le v_0<p$ with boundedness precisely for $v>v_0$
among $v\ge1$ occurs by taking $\lambda=p/v_0-1$.

We first complete the proof of Theorem~\ref{thm:matrix}.
For a fixed width $h$, an angular cell $I$ of length $h/t$ is
naturally associated with $|x|\asymp t$. Taking every such average
would charge a point of the plane once for each width. We keep
only those angular cells where the average has increased substantially.

\begin{lem}\label{lem:forestall}
For $g\ge0$ on the plane there is a nonnegative array $a$ on pairs
$h\in\mathcal H$, $h\le |I|$, with
\[
 \K_h^0 g(s)\le \sum_{\substack{I\ni s\\|I|\ge h}}
                     \frac{h}{|I|}a_{h,I}
    \quad(s\in[0,1],\ h\in\mathcal H,\ h\le1),\qquad
 \|a\|_{L^{p,u}(\omega)}\lesssim_p\|g\|_{p,u}
\]
simultaneously for $1<p<2$, $1\le u\le\infty$, provided the
rightmost norm is finite for at least one such pair.
Conversely each such array is realised up to an absolute factor
by a single $g$ with $\|g\|_{p,u}\lesssim\|a\|_{L^{p,u}(\omega)}$.
\end{lem}

\begin{proof}
For $t\in\mathcal H$, $0<t\le1$, put
\[
 Q_t=[-t,t]\times[-2t,2t],\qquad
 R_{t,I}=\{(x,y):t/4<|x|\le t,\ y/x\in 9I\}.
\]
Here $9I$ is the closed interval with the same centre and nine
times the length of $I$. Write $c_t,b_{t,I}$ for
the averages of $g$ on these two sets. For $t>h$ the part of
the centred tube in this band lies in $R_{t,I}$ for the cell
of length $h/t$ containing $s$, since $|y/x-s|\le4h/t$.
The part at $|x|\le h$ lies in $Q_h$. Hence
\begin{equation}\label{eq:centband}
 \K_h^0g(s)\lesssim h c_h+
                \sum_{h<t\le1} t\, b_{t,I(h/t,s)} .
\end{equation}

At each $t$ keep the root and, below each kept $J$, keep the
maximal subcells $I$ with $b_{t,I}>64 b_{t,J}$. Their lengths
sum to at most $|J|/2$. Indeed choose disjoint $9I$ greedily by
decreasing length. Their triples cover all the original intervals.
The selected $R_{t,I}$ are disjoint subsets of $R_{t,J}$, and
$|R_{t,I}|$ is a constant times $t^2|I|$. Thus the sum of the
lengths of the original subcells is at most $27|J|/64$.
At a zero average no descendant qualifies.

Give $(t,J)$ for kept $J$ weight $t^2|J|$, and $t$ in the
central term weight $t^2$. With these weights the joint
$L^{p,u}$ norm of the averages $b_{t,J},c_t$ is $O_p(\|g\|_{p,u})$.
Indeed at level $\lambda>0$ take the maximal kept cells with
$b_{t,J}>\lambda$ at each $t$. Their kept descendants cost at
most their own total weight. Use the same disjoint selection
among the $9J$ and sum over the disjoint bands in $x$.
For the $Q_t$ it suffices to count the largest qualifying $t$
up to a geometric factor. In either case the total weight above
$\lambda$ is at most
\[
 C\lambda^{-1}\int_{\{g>\lambda/2\}}g
         \lesssim\sum_{j\ge-1}2^j|\{g>2^j\lambda\}|.
\]
Take the $p$-th root, multiply by $\lambda$ and sum in
$L^u(d\lambda/\lambda)$ with weights $2^{-j(1-1/p)}$.
This proves the assertion by the distribution formula.

Replace each $I$ in \eqref{eq:centband} by its smallest kept
ancestor $J$, allowing a factor 64. With $|I|=4^{-d}|J|$, place
\[
  a^{(d)}_{h,J}=4^d b_{t,J}\qquad\text{at}\qquad h=4^{-d}t|J|.
\]
For fixed $d\ge0$ this is injective in $(t,J)$, the weight is
$4^{-2d}t^2|J|$, and $(h/|J|)a^{(d)}_{h,J}=t b_{t,J}$.
The norm cost is thus $O_p(4^{-d(2/p-1)}\|g\|_{p,u})$.
Add these arrays and place $c_h$ at $(h,[0,1])$.
The sum converges in the required estimate since $p<2$.
Here the Lorentz triangle inequality for sums with a single
constant follows by replacing the rearrangement by its initial
average, at cost at most $p'$ by Hardy's inequality.
An absolute multiple gives $a$.

Conversely take the supremum of $a_{h,I}$ times the indicators of the parallelograms
\[
 h/(2|I|)\le x\le h/|I|,\qquad |y-s_I x|\le 2h,
\]
where $s_I$ is the midpoint. The areas are $2\omega_{h,I}$, so
the input estimate follows by a union bound. At fixed $h$ and
$s\in I$ this parallelogram contains the portion of the centred
tube on the given $x$-interval. Those intervals along the path
of $s$ are disjoint, giving at least a quarter of the stated sum.
\end{proof}

\begin{proof}[Completion of the proof of Theorem~\ref{thm:matrix}]
For $g_s=\X_0 f(s,\cdot)\ind_{[-1,1]}$ and $h\le1$,
\[
 h^{1/r}\K_h^0 f(s)\le h^{1/r}(2h)^{-1}\int_0^{2h}g_s^*(t)\,dt .
\]
The $\ell^v$ norm on the geometric widths is $\lesssim_p\|g_s\|_{r,v}$
by geometric convolution, and $2g_s\le\mathcal R f(s,\cdot)$.
In turn, the centred tubes dominate the matrix in norm.
Indeed any finite array may be reduced to $h\le|I|$ by sending
$(h,a_{h,I})$ to $(ch,c^{-2/p}a_{h,I})$ for a common small
power $c$ of four. The weights scale by $c^2$ and the output
coordinates are relabelled. Now use Lemma~\ref{lem:forestall}
and $1+1/r=2/p$.

Finally take $f\ge0$ bounded of bounded support and finitely many
transverse lengths $h\in\mathcal H$. By an isotropic dilation
$f(z)\mapsto c^{-2/p} f(z/c)$ with $h$ changed to $ch$, $c\in\mathcal H$,
we may assume $|x|\le1$ on the support and $h\le1$ on the list.
This preserves the input norm and the values of
$h^{1/r}(\mathcal R f(s,\cdot))^*(h)$. Now $\X f=\mathcal R f/2$.
By \eqref{eq:centre}, \eqref{eq:lorcent} and Lemma~\ref{lem:forestall}
there is one array $a$ with $\|a\|_{L^{p,u}(\omega)}\lesssim_p\|f\|_{p,u}$
such that at every $s$ and all these lengths
\[
 h^{1/r}(\mathcal R f(s,\cdot))^*(h)
 \lesssim h^{1/r}\K_h^0(Sf)(s)\le(\mathcal T a)_h(s).
\]
Only finitely many pairs occur on these paths. Take the mixed
norm and exhaust the lengths. On $[h/4,h)$ the function
$t^{1/r}g^*(t)$ lies between $4^{-1/r}h^{1/r}g^*(h)$ and
$4^{1/r}(h/4)^{1/r}g^*(h/4)$. This compares the sequence and
Lorentz norms uniformly in $v$, including infinity.
Monotone approximation completes the proof.
\end{proof}
\begin{proof}[Proof of Theorem~\ref{thm:fine}]
Put $a=p/v$, $d=b/v$ and $Hz(s)=\sum_{I\ni s}|I|^{-\sigma/a}z_I$.
By Theorem~\ref{thm:matrix} we need the norm of $\mathcal T$
on $L^{p,1}(\omega)$. For a finite set $F$ of pairs set
$z_I=(\sum_{h:(h,I)\in F}h^2/|I|)^{1/a}$. Then
\[
 \|\mathcal T\ind_F(s)\|_{\ell^v}^v\asymp_p Hz(s),\qquad
 \|z\|_a^a=\omega(F).
\]
Indeed for each $h,s$ the terms in the matrix sum are geometric
in the depth, so one can move the power $v$ inside the sum.
For each $I$ the remaining sum over $h$ is comparable to its
largest term. Conversely any finite $z\ge0$ is realised up to
constants by one width per positive entry, rounding
$(|I|z_I^a)^{1/2}$ up to a power of four.

A nonnegative simple function of $L^{p,1}(\omega)$ norm one
and finite support is a convex combination of
$\ind_F/(p\,\omega(F)^{1/p})$ by layer cake. The left side to
power $v$ is convex in the input. Use the same combination of
$z/(p\,\omega(F)^{1/p})^v$ on the right, bounded in $\ell^a$.
Thus the required norm to power $v$ is comparable to
$\|H\|_{\ell^a\to L^d(\mu)}$ without convexity of $L^d(\mu)$.
Finally apply the tree proof in Section~\ref{sec:trace} to finite
depths with $\gamma_I=|I|^{-\sigma\tau}$ and pass to the limit.
Here $a'=1+\tau=a\tau$, $\gamma_I\mu(I)^{a'-1}=D_I^\tau$
and $va'=p\tau$. For $d>a$ the same geometric sums use
$|I|^{\sigma\tau}$ in place of $|I|$. This proves \eqref{eq:fine}.
\end{proof}

\begin{cor}\label{cor:match}
For $0<b<\infty$ and $1\le u\le p$,
\[
 \|\mathcal R\|_{L^{p,u}\to L^b(\mu;L^{r,u})}
 \asymp_{p,b}\|\mathcal R\|_{L^p\to L^b(\mu;L^{r,p})}.
\]
If $1\le v<u\le\infty$, the map from $L^{p,u}$ into $L^b(\mu;L^{r,v})$
is unbounded for every nonzero $\mu$.
\end{cor}
\begin{proof}
The upper bound follows by interpolation between $u=1$ and $u=p$,
which agree by \eqref{eq:fine} and Corollary~\ref{cor:full}.
Explicitly, take $\|f\|_{p,u}=1$ and split into disjoint rank blocks
$2^j\le t<2^{j+1}$, splitting ties. On block $j$ put $a_j=2^{j/p}f^*(2^j)$
and $f_i=2^{-j/p}a_j^{u/i}$ for $i=1,p$. Then
$\sum a_j^u\lesssim1$, so $\|f_1\|_{p,1}+\|f_p\|_p\lesssim1$ by layer
cake and disjointness. If $1/u=1-\theta+\theta/p$ then
$|f|\le f_1^{1-\theta}f_p^\theta$. Apply H\"older on lines, the same
product bound for rearrangements at $2t$ using the factors at $t$,
then H\"older in $dt/t$ and in $d\mu$.

For the reverse let $f$ be bounded of bounded support with $\|f\|_p=1$,
and set\hfil\break $F_N(z)=\max_{1\le j\le N}2^{2j/p}|f(2^jz)|$.
The union bound and a change of variables give
\[
 |\{F_N>\lambda\}|\le\int\sum_{j=1}^\infty 2^{-2j}
 \ind_{\{2^{2j/p}|f|>\lambda\}}\lesssim\lambda^{-p}\int|f|^p.
\]
The last inequality sums a geometric tail at each point.
For $0<\lambda<1$ use the fixed support area instead. Integrating
up to $2^{2N/p}\|f\|_\infty$ gives
$\limsup_N N^{-1/u}\|F_N\|_{p,u}\lesssim1$.
Writing $g_s=\mathcal R f(s,\cdot)$, the output rearrangement dominates
$2^{j/r}g_s^*(2^jt)$. Integrating on $2^{-j-1}a<t<2^{-j}a$ for
$j=1,\ldots,N$ and maximising in $a$ gives transverse $L^{r,v}$ norm at
least $cN^{1/v}\|g_s\|_{r,\infty}$. For $v=u$ use Theorem~\ref{thm:radon}
and truncation. For $v<u$ let $N\to\infty$ with $f$ a normalised disc.
\end{proof}

\subsection{Larger input indices}
\begin{thm}\label{thm:large}
In Theorem~\ref{thm:matrix} let $p<u<\infty$, $u\le v$ and
$\rho=u/p'$. For general direction measures the common norm $N$
up to constants satisfies
\[
 N^u\asymp_{p,b,u}
 \begin{cases}
   \displaystyle\sup_I |I|^{-\rho}\mu(I)^{u/b},& b\ge u,\\[3pt]
   \displaystyle\|M_\rho\mu\|_{L^{b/(u-b)}(\mu)},& b<u .
 \end{cases}
\]
At $u=\infty$ the norm is infinite for every nonzero $\mu$.
\end{thm}
\begin{proof}
For any finitely supported $y_I\ge0$ use one different width $h_I$
for each positive entry, chosen so that $w_I=h_I^2/|I|$ increase
at least geometrically in some enumeration (by factors at least two).
Set $a_{h_I,I}=y_I^{1/u}w_I^{-1/p}$. The sum of any subset of
the weights is at most twice its maximum. Thus the distribution
formula gives $\|a\|_{L^{p,u}(\omega)}^u\lesssim_{p,u}\sum_I y_I$.
The output to power $u$ dominates $\sup_{I\ni s}|I|^{-\rho}y_I$.
One cell for $b\ge u$ and \eqref{eq:stopping} with $(p,\alpha)$
replaced by $(u,\rho)$ for $b<u$ prove necessity. At $u=\infty$
use $w_I^{-1/p}$ on all cells of a fixed depth $n$ with such
widths. The weak input norm is bounded and the output is at least
$4^{n/p'}$ everywhere.

For sufficiency let $B=\max(b,u)>p$ and suppose first that a
measure $\nu$ satisfies $\nu(I)\le|I|^\lambda$, $\lambda=B/p'$.
On the cells with mass $m\{I\}=1/|I|$ consider
$Ac(s)=\sum_{I\ni s}c_I/|I|$. For $1<p_0<p<p_1<2$
close enough to $p$, put $B_i=\lambda p_i'>p_i$.
The $d>a$ case of the tree estimate in Section~\ref{sec:trace}
gives $A:L^{p_i}(m)\to L^{B_i}(\nu)$. Indeed use $a=p_i$, $d=B_i$,
$\gamma_I=1/|I|$ and $z_I=c_I|I|^{-1/p_i}$, truncating the angle
tree at a common depth. Since $1/B_i=(1-1/p_i)/\lambda$, real
interpolation \cite[Theorem~5.3.2]{BL} gives
\[
 A:L^{p,u}(m)\longrightarrow L^{B,u}(\nu)\subset L^B(\nu).
\]
By Minkowski in $L^{B/u}(\nu)$ and $v\ge u$,
\[
 \|\mathcal T a\|_{L^B(\nu;\ell^v)}^u
 \lesssim_{p,B,u}\sum_h h^{2u/p}\|a_{h,\cdot}\|_{L^{p,u}(m)}^u
 \le \|a\|_{L^{p,u}(\omega)}^u .
\]
The last inequality follows by raising the sum of the distribution
functions weighted by $h^2$ to the power $u/p>1$.

For $b\ge u$ normalise $\mu$ by $\sup_I\mu(I)/|I|^\lambda$.
For $b<u$ assume the proposed bound finite and take
$d\nu=d\mu/M_\rho\mu$. Then $\nu(I)\le|I|^\rho$ and H\"older gives
$\|g\|_{L^b(\mu)}^u\le\|g\|_{L^u(\nu)}^u
\|M_\rho\mu\|_{L^{b/(u-b)}(\mu)}$.
\end{proof}

\begin{proof}[Proof of Corollary~\ref{cor:scalereg}]
Suppose $\beta>p-1$. For $u\le p$ use Corollary~\ref{cor:match}
with $b=\beta p'>p$, the cell test in Corollary~\ref{cor:full}
and embeddings. For $p<u\le v$ apply Theorem~\ref{thm:large}.
Necessity of $v\ge u$ follows from Corollary~\ref{cor:match}.
A level-$n$ cell of mass $\gtrsim4^{-n\beta}$ in the matrix forces
$b\le\beta p'$. Using one width per occupied cell as in the preceding
proof, with $y_I=1$ for finite $u$, forces $u\le\beta p'$ since at most
$O(4^{n\beta})$ cells are occupied. If $\beta=p-1$ use
Theorem~\ref{thm:corner} and the same one-cell test. The fan
obstructions there are uniform on the support even for $b<1$.
If $\beta<p-1$, use the indicator in \eqref{eq:fan} with $L=1$
and dimension $\beta$. The ratio is $\gtrsim h^{1/r-(1-\beta)/p}$
and diverges as $h\downarrow0$.
\end{proof}
\section{Testing the direction measure on the scaling line}\label{sec:mass}
We eliminate the widths from the matrix in \eqref{eq:matrix}.
The remaining test uses translations indexed by the \emph{mass}
of each cell. For
example, in a tree with slowly varying branching this leads to an
ordinary convolution on the integers. For background on testing
positive dyadic operators, see H\"anninen \cite{Ha} and
H\"anninen, Hyt\"onen and Li \cite{HHL}. Here the joint Lorentz
norm lets a single sequence test every translate of the mass index.

Throughout this section let $1<p<2$, $\sigma=p-1$, $q=p'$ and
$1/r=2/p-1$. Write $N$ for the full line norm in
Theorem~\ref{thm:matrix}. The case $v<u$ is excluded by
Corollary~\ref{cor:match}, and Theorem~\ref{thm:large} treats $u>p$.
For $u\le\min(v,p)$ and $b>p$ we have
\[
 N^q\asymp_{p,b}\sup_I\mu(I)^{q/b}/|I| .
\]
Indeed use Corollaries~\ref{cor:match} and~\ref{cor:full} for
sufficiency and test one matrix entry for necessity.

\subsection{A test by translates of one sequence}
It remains to consider
\[
 0<b\le p,\qquad 1\le u\le\min(v,p),\qquad
 \bar v=\min(v,p).
\]
Set
\[
 U=\frac{\sigma u}{p-u},\qquad V=\frac{\sigma\bar v}{p-\bar v},
 \qquad B=\frac{\sigma b}{p-b},
\]
with zero denominators giving infinity. Thus $1\le U\le V\le\infty$.
For each positive-mass cell $I$ put
\[
 m_I=\mu(I),\qquad d_I=\frac{m_I^{q-1}}{|I|},\qquad
 \ell_I=\lfloor -q\log_4 m_I\rfloor .
\]
Omit zero-mass cells. For a nonnegative sequence $w$ on $\mathbb Z$ and
a cell $J$ define
\[
 P_J(s)_i=\sum_{s\in I\subseteq J}d_I w_{i-\ell_I},\qquad
 [F]_J=\inf\{t\ge0:\mu\{s\in J:F(s)>t\}\le m_J/4\}.
\]
Define the local tests and their maximal function by
\begin{equation}\label{eq:masslocal}
 A_J(w)=
 \begin{cases}
 [\,\|P_J\|_{\ell^V}\,]_J,&V<\infty,\\
 \sup_i[P_J(\cdot)_i]_J,&V=\infty,
 \end{cases}
 \qquad A(w)(s)=\sup_{J\ni s}A_J(w).
\end{equation}
At $V=\infty$ each coordinate is tested separately on $J$.
In particular the supremum is outside the quantile.

\begin{thm}[Mass scales]\label{thm:mass}
With the assumptions above,
\begin{equation}\label{eq:mass}
 N^q\asymp_{p,b,u,v}
     \sup_{\|w\|_{\ell^U}\le1,\ w\ge0}
                      \|A(w)\|_{L^B(\mu)} .
\end{equation}
Finite sequences and finite depths suffice on the right.
In particular, once $v\ge p$, increasing $v$ up to infinity
changes the norm by at most a constant.
\end{thm}

For $b=p$, the local quantiles in \eqref{eq:masslocal} can be
replaced by averages, as we show below. In particular if $b=p\le v$ then
\begin{equation}\label{eq:massbin}
 N^q\asymp_{p,u,v}\sup_{J}
 \left\|\left(\frac1{m_J}
   \sum_{\substack{I\subseteq J\\\ell_I=j}}\frac{m_I^q}{|I|}
                   \right)_{j\in\mathbb Z}\right\|_{\ell^{u'/q}} .
\end{equation}
Indeed take the supremum over $w$ by $\ell^U$ duality, since
$U'=u'/q$. This interpolates at the level of the test between
a single mass scale when $u=1$ and the entire local energy when $u=p$.

\subsection{Two uses of the input distribution}
In this section index the array by $k=\log_4 h$ and $I$, writing
$a_{kI}$ for its entries and $\omega_{kI}=4^{2k}/|I|$. The adjoint
of $\mathcal T$ relative to $\omega$ has entries
$4^{-2k/q}m_I g_{kI}$, where $g_{kI}$ is the average of $g_k$
on $I$. Taking $q$-th powers cancels the width in $\omega$,
leaving $m_I d_I$. Taking logarithms shifts a level of
$4^{-2k}g_{kI}^q$ by $-\ell_I$ up to rounding. The next lemma
allows us to use the input distribution at exactly that shifted
level, in either direction.

\begin{lem}\label{lem:budget}
If $a\ge0$ is a finite array of norm one, there are $e_{kI}\ge0$
and $w\ge0$ with $\sum\omega_{kI} e_{kI}\lesssim1$ and
$\|w\|_{\ell^U}\lesssim1$ such that for all $z>0$,
\begin{equation}\label{eq:youngbudget}
 a_{kI}z\lesssim e_{kI}+z^q w_{\lfloor q\log_4 z\rfloor}.
\end{equation}
Conversely, suppose an array is the maximum of entries
$4^{n/p}w_n$ placed at pairs $(k,I)$, possibly with repetitions.
For $\|w\|_{\ell^U}\lesssim1$, summing over placements,
\begin{equation}\label{eq:assemble}
 \|a\|_{L^{p,u}(\omega)}^p\lesssim
                \sum_{(k,I,n)}\omega_{kI}4^n w_n .
\end{equation}
\end{lem}
\begin{proof}
On $4^j\le a_{kI}^p<4^{j+1}$ let $\gamma_j$ be the sum of
$\omega_{kI}a_{kI}^p$ over the block. By the distribution formula
$\sum\gamma_j^{u/p}\lesssim1$. Use only nonempty blocks and put
$\lambda_j=\gamma_j^{(1-u/p)/\sigma}$. Then
$\|\lambda\|_{\ell^U}\lesssim1$, with $\lambda_j=1$ if $u=p$.
Set $e_{kI}=a_{kI}^p\lambda_j^{-\sigma}$ on the block and zero
elsewhere. This has the required cost. If $a_{kI}z>e_{kI}$
and $4^n\le z^q<4^{n+1}$, then $4^{j-n}<4\lambda_j^p$ and
$a_{kI}z\lesssim z^q4^{(j-n)/p}$. Take
\[
 w_n=\sup_{j:\,4^{j-n}<4\lambda_j^p}4^{(j-n)/p}
\]
with empty supremum zero. For $U<\infty$ sum the $U$-th powers
first over $n$ for each $j$, obtaining $O(\sum_j\lambda_j^U)$.
The supremum case is immediate.

For \eqref{eq:assemble} let $W_n$ be the sum of the weights of
placements at $n$. By the union bound and $u/p\le1$, the distribution
formula gives
\[
 \|a\|_{p,u}^u\lesssim\sum_n(4^n W_n w_n)^{u/p} w_n^{\sigma u/p}.
\]
Apply H\"older with exponents $p/u$ and $p/(p-u)$.
\end{proof}

\subsection{Sufficiency in Theorem~\ref{thm:mass}}
Use finite depths and widths. These bounds will be independent
of the truncations. For a subcollection $\mathcal C$ of cells
restrict both the matrix and $P_J$ to $\mathcal C$. For a fixed $w\ge0$ let $K$ be
the supremum over $J$ of the resulting $A_J(w)$. Replacing the
quantiles by averages costs at most an absolute factor after
taking this supremum. To see this, start at $J$ and stop when
the running norm first exceeds $K$, using a single fixed coordinate
when $V=\infty$. The stopping cells have total mass at most $m_J/4$.
One increment has size at most $K$, by testing its own cell.
Up to the stop the size is at most $2K$. If $L$ is the largest
average, the strict descendants add at most $L/4$ on average by
summing first over the children of the stops. Thus $L\le 2K+L/4$.
The reverse follows from Markov's inequality.

Now let $a\ge0$ have norm one. Take the same $e,w$ from
Lemma~\ref{lem:budget} for every $\mathcal C$, replacing $w_i$ by
$w_i+w_{i-1}$ to allow for rounding. We claim
\begin{equation}\label{eq:groupbound}
 \|\mathcal T_{\mathcal C}a\|_{L^p(\mu;\ell^{\bar v})}
 \lesssim K^{1/q}
       \left(\sum_{I\in\mathcal C,k}\omega_{kI}e_{kI}\right)^{1/p}.
\end{equation}
Test against $g_k\ge0$ of norm one in $L^q(\mu;\ell^{\bar v'})$.
The pairing has coefficients $\omega_{kI}4^{-2k/q}m_I g_{kI}$.
For $t>0$ apply \eqref{eq:youngbudget} at $z=4^{-2k/q}m_Ig_{kI}/t$
to the positive terms and multiply by $t$. Group by
$i=\lfloor q\log_4(g_{kI}/t)\rfloor-2k$. As
$\lfloor q\log_4 z\rfloor$ equals $i-\ell_I$ or $i-\ell_I-1$, we obtain
\[
 \langle\mathcal T_{\mathcal C}a,g\rangle
 \lesssim t\sum_{I\in\mathcal C,k}\omega_{kI}e_{kI}
  +t^{1-q}\sum_{I\in\mathcal C}m_I d_I
                  \sum_i w_{i-\ell_I}z_{I,i},
 \qquad z_{I,i}=\sum_{k\ {\rm in\ group}\ i} g_{kI}^q .
\]

Put $Z_i(s)=\sup_{I\ni s} z_{I,i}$. We have
\begin{equation}\label{eq:envelope}
                  \int\|Z\|_{\ell^{V'}}\,d\mu\lesssim1.
\end{equation}
Indeed, with $M$ the dyadic maximal average for $\mu$,
\[
 Z_i\le4\sum_{k:\ t^q4^{i+2k}\le(Mg_k)^q}t^q4^{i+2k}.
\]
For each $i$ the sum is geometric in $k$. Raise to $V'=\bar v'/q$,
move the power inside up to a constant, and sum first over $i$
for each $k$. This bounds $\|Z\|_{\ell^{V'}}$ by
$C\|(Mg_k)_k\|_{\ell^{\bar v'}}^q$, also for $V'=\infty$.
For clarity, let $G=\|(g_k)_k\|_{\ell^{\bar v'}}$ and
$\theta=q/\bar v'$. If $0<\theta<1$, write
$g_k=G^{1-\theta}f_k^\theta$ with $\sum f_k^q=G^q$, taking
$f_k=0$ where $G=0$. Apply H\"older to each average and then
to the integral, using the scalar $L^q$ maximal inequality for
$G$ and each $f_k$. The cases $\theta=0,1$ follow directly
by domination by $MG$ or by summing scalar bounds.

We bound the second sum in the pairing by $O(K)$. For $V<\infty$
let $\widehat z_{I,i}=\max_{J\supseteq I}z_{J,i}$. Group cells by
$2^j<\|\widehat z_I\|_{\ell^{V'}}\le 2^{j+1}$ and take maximal
cells $J$ in each group. On each path inside $J$ the last
$\widehat z_I$ in the group dominates all earlier $z_I$ there.
Thus the contribution under $J$ is at most
\[
 2^{j+1}\int_J\|P_J(s)\|_{\ell^V}\,d\mu(s)\lesssim 2^j K m_J .
\]
Here $P_J$ is restricted to $\mathcal C$. Sum over $j,J$ using
\eqref{eq:envelope}. For $V=\infty$ group by each coordinate
$\widehat z_{I,i}$ separately and first obtain
$O(K\int Z_i\,d\mu)$ for that coordinate. Then sum in $i$.
Optimising in $t$ proves \eqref{eq:groupbound}.

This proves sufficiency for $b=p$. For $b<p$, assign $I$ to
$\mathcal C_j$ when $2^j<\max_{J\supseteq I} A_J(w)\le2^{j+1}$,
using the unrestricted test. Its restricted $K$ is at most
$2^{j+1}$ since a cell with a larger test has no descendants in
$\mathcal C_j$. The case $w=0$ is trivial. At $s$ only indices
with $2^j<A(w)(s)$ contribute. Hence H\"older in $j$ gives
\[
 \|\mathcal T a(s)\|_{\ell^v}
 \lesssim A(w)(s)^{1/q}
     \left(\sum_j 2^{-jp/q}
            \|\mathcal T_{\mathcal C_j}a(s)\|_{\ell^{\bar v}}^p\right)^{1/p}.
\]
The last factor has bounded $L^p$ norm by \eqref{eq:groupbound}.
Use $1/b=1/(qB)+1/p$ to conclude, also when $b<1$.

\subsection{Necessity in Theorem~\ref{thm:mass}}
Truncate the tree and start with a nonzero finite $w$ of norm one.
On the smallest integer interval containing its support replace
$w_n$ by $\sum_j4^{-|j-n|/(2p)}w_j$, keeping it zero outside.
This only increases the test, costs a bounded factor in $\ell^U$,
and makes $4^{n/p}w_n$ increase at least geometrically on that
interval. Thus a maximum of these heights dominates their sum
over distinct indices up to a constant.

We first give a construction inside one cell $J$. Fix $t>0$ and
$D\ge1$. Use a subtree rooted at $J$, possibly empty, stopped
so that the running $\ell^V$ norm never exceeds $Dt$. When
$V=\infty$ retain just one fixed coordinate $i_0$ and stop
according to that coordinate. For $V<\infty$ write
\[
 R_I(i)=\sum_{I\subseteq L\subseteq J} d_L w_{i-\ell_L},\qquad
 \alpha_{I,i}=(R_I(i)/t)^{V-1}
\]
on the retained cells. For $V=1$ use $\alpha_{I,i}=1$, and for
$V=\infty$ use $\alpha_{I,i}=\ind_{\{i=i_0\}}$. Write $R(s)$ for
the final vector on a path, restricted to the chosen coordinate
if necessary. An empty retained tree has zero potential.
Along each path,
\begin{equation}\label{eq:pathchoose}
 \|(\sup_{I\ni s}\alpha_{I,i})_i\|_{\ell^{V'}}\lesssim_D1,\qquad
 \sum_{I\ni s,i}d_I w_{i-\ell_I} \alpha_{I,i}\lesssim_D t .
\end{equation}
Here and below constants may depend on the fixed exponents.
The second sum is $\gtrsim t$ wherever $\|R(s)\|_{\ell^V}\ge t$.
Indeed for finite $V$ it is at least
$t^{1-V}\|R(s)\|_{\ell^V}^V/V$ by summing the increments of the
$V$-th powers. The upper bounds follow from monotonicity and
H\"older, and the one-coordinate assertion is immediate.

Let $L>0$. At each retained pair $(I,i)$ with $w_{i-\ell_I}\alpha_{I,i}>0$, choose
the unique integer $k$ with
\[
             4^{i+2k}\le L \alpha_{I,i}<16\,4^{i+2k}.
\]
Place $4^{n/p} w_n$ at $(k,I)$ for $n=i-\ell_I$ and take maxima.
Its charge in \eqref{eq:assemble} is at most
$4L m_I d_I \alpha_{I,i} w_n$ since $4^{-\ell_I}\le4m_I^q$.
By \eqref{eq:pathchoose} the total charge is $O_D(Lt m_J)$.

We claim that wherever the stopped potential reaches $t$,
\begin{equation}\label{eq:placementmass}
                 \|\mathcal T a(s)\|_{\ell^v}\gtrsim_D L^{1/p}t.
\end{equation}
The contribution of this placement at $s\in I$ is comparable to
$L^{1/p}d_I \alpha_{I,i}^{1/p}w_n$. At a fixed $(k,I)$ distinct $i$
give distinct $n$, so these contributions can be added by the
geometric growth imposed on the heights. For $v<p$, pair the
output with the sequence whose $k$-th coordinate is the largest
$\alpha_{I,i}^{1/q}$ assigned to $k$ on the path, or zero.
Its $\ell^{v'}$ norm is bounded. For fixed $i$ the assigned
values of $\alpha_{I,i}$ lie in successive geometric ranges indexed
by $k$. Thus their maxima in those ranges raised to $v'/q=V'$
sum to at most a constant times $(\sup_{I\ni s} \alpha_{I,i})^{V'}$.
Sum over $i$ and use \eqref{eq:pathchoose}, taking suprema
if $v=1$. The pairing now gives \eqref{eq:placementmass}.
For $v\ge p$ the single coordinate uses just one $k$.

For $b=p$ take a cell with maximal $A_J(w)>0$ and put
$t=A_J(w)/2$. On a set of mass greater than $m_J/4$ the norm
(or one fixed coordinate) exceeds $t$. Stop each path at its
first crossing, keeping the crossing cell. Each increment is
at most $2t$ by its own local test. Use $D=3$, $L=1$.
The ratio of \eqref{eq:placementmass} in $L^p$ to the cost
bound in \eqref{eq:assemble} gives $N^q\gtrsim t$.

For $b<p$ put $E_j=\{A(w)>2^j\}$. For each $j$ use all maximal
$J$ with $A_J(w)>t=2^j$. They partition $E_j$.
Choose the tested norm or coordinate separately on each $J$ and
stop at the first crossing of $t$. If an increment exceeds
$2^m t$ for a fixed large integer $m$, discard that cell and
its descendants on this path. Such a cell lies in $E_{j+m}$
by its own test. Thus \eqref{eq:placementmass} holds on a set
of mass at least $\mu(E_j)/4-\mu(E_{j+m})$ using
$D=1+2^m$ and $L=t^{B-1}$. Take the maximum of all arrays.
Its input cost to power $p$ is bounded by a constant times
$S=\sum_j2^{jB}\mu(E_j)$ by \eqref{eq:assemble}.
Since $(B-1)/p+1=B/b$, the output norm to power $b$ is at least
a constant times
\[
 \sum_j2^{jB}\big(\mu(E_j)/4-\mu(E_{j+m})\big)
             =(1/4-2^{-mB})S.
\]
Indeed the sum of the geometric levels attained at any point
is bounded by a constant times their supremum. Choose $m$ with
$2^{-mB}<1/8$. Here $S$ is finite on the truncated tree, and
countable maxima follow by monotone convergence. The quotient
gives $N^q\gtrsim S^{1/B}\asymp\|A(w)\|_{L^B}$.

This finishes the proof of Theorem~\ref{thm:mass}, since all
tests increase to the unrestricted ones under truncation. To see
this for a quantile, use continuity from below of the sets on which
the truncated functions exceed a fixed level.\hfill$\square$

\subsection{The logarithmic threshold}
\begin{proof}[Proof of Theorem~\ref{thm:logmass}]
The hypotheses are nonvacuous for every $\lambda\ge0$.
Use the measure $\nu$ before taking copies in the proof of
Proposition~\ref{prop:spectrum}. Each occupied cell at depth $j$
has mass comparable to
\[
       m_j=4^{-\sigma j}(1+j)^{-\lambda}.
\]
At a boundary point of the support one may take an occupied
cell with that point in its closure at a comparable finer scale.

In general the upper ball bound implies $m_I\lesssim m_j$
at depth $j$. Under the two-sided hypothesis there are also
$O(1/m_j)$ positive cells at that depth, by packing. One such
cell has mass $\gtrsim m_j$, so the single-entry test forces
$b\le p$. Using distinct widths as in Theorem~\ref{thm:large}
forces $u\le p$, since $4^{j/q}m_j^{1/u}\to\infty$ if $u>p$.
Also $u\le v$ by Corollary~\ref{cor:match}.

We reduce \eqref{eq:mass} to the operator
\[
 H_\lambda w(i)=\sum_{n\ge0}(1+n)^{-\lambda/\sigma}w_{i-n},
 \qquad H_\lambda:\ell^U\longrightarrow\ell^V .
\]
For the upper bound only upper growth is needed. Along any path
and for each $n\ge0$, the sum of $d_I$ over $\ell_I=n$ is at most
$C(1+n)^{-\lambda/\sigma}$. Indeed those terms are comparable
to $4^{j-n/p}$, so it suffices to bound the deepest one.
For $j<n/(2p)$ this is exponentially small. Otherwise use
$d_I\lesssim(1+j)^{-\lambda/\sigma}$. Thus $P_J\lesssim H_\lambda w$
coordinatewise.

For the reverse take a finite depth range. At each $j$ the cells
with $m_I<c m_j$ have total mass at most $1/8$ for a fixed small
$c>0$. In the remaining cells $d_I\asymp (1+j)^{-\lambda/\sigma}$
and $\ell_I$ differs by a bounded amount from
\[
              n_j=\lfloor pj+q\lambda\log_4(1+j)\rfloor .
\]
The $n_j$ increase with bounded gaps starting at zero.
Replace $w_i$ by $\widetilde w_i=\sum_{|a|\le C}w_{i+a}$ with
$C$ covering both the gaps and the rounding errors. At the root,
the contribution at depth $j$ from such a cell dominates up to
constants the terms $n_j\le n<n_{j+1}$ of $H_\lambda w$.
To see that the local quantile also suffices, pair the truncated
convolution with a nonnegative norming vector in $\ell^{V'}$,
taking one coordinate for $V=\infty$. The expected sum of terms
in this pairing lost by omitting the small cells is at most
one eighth of the total. At least half the total remains on
a set of measure at least $3/4$. Thus $A_{[0,1]}(\widetilde w)$
dominates the truncated norm up to a constant. Increase the
truncation to prove the reduction.

For completeness write $a=\lambda/\sigma$ and
$a_*=1-1/U+1/V$. Testing an interval of $N$ integers shows
$a\ge a_*$. For $a>a_*$ Young's inequality gives the bound.
If $U=V$, interval tests require summability, which fails at
equality.
For $U=1$ or $V=\infty$, the kernel must belong to $\ell^V$
or $\ell^{U'}$ respectively, and equality works only for
$(U,V)=(1,\infty)$. Finally suppose $1<U<V<\infty$ and
$a=a_*$. For $R\ge1$ the terms $n<R$ are at most
$C R^{1/U-1/V}Mw(i)$ by dyadic summation, with $M$ the
one-sided maximal average on $\mathbb Z$. The tail is at most
$C R^{-1/V}\|w\|_U$ by H\"older. Take
$R=(\|w\|_U/Mw(i))^U$ when the denominator is positive.
The strong $\ell^U$ maximal inequality proves the claim.
Since $\sigma a_*=\sigma-p(1/u-1/\bar v)$ this gives
\eqref{eq:logthreshold} including both endpoint conventions.
\end{proof}

\begin{rem}\label{rem:singularlog}
The same threshold holds for the singular measures
$\mu_\lambda$ of Proposition~\ref{prop:spectrum}, although their
maximal ball masses have no logarithmic gain. Indeed a single
copy gives necessity. Inside each copy the factor
$m_I^{q-1}/|I|$ changes only by a fixed constant and the mass
indices undergo a common translation up to rounding. The
preceding pointwise convolution bound applies after that
translation. For a testing interval starting at zero the extra
path terms, from successive cells starting at zero, each have
$\ell^V$ norm $O(\|w\|_{\ell^U})$ and their number has bounded
average by geometric mass decay. Thus \eqref{eq:masslocal} is
bounded uniformly. Consequently even among singular measures of
the same exact dimension and concentration order the equality
case can depend on the distribution of mass across the tree.
\end{rem}

\subsection{Comparing the two suprema}
\begin{proof}[Proof of Theorem~\ref{thm:swap}]
For each $s$, the normalised tube averages are bounded by a
constant times the weak $L^r$ norm of $\mathcal R f(s,\cdot)$,
by integration over the offset interval. The reverse norm bound
already holds for the centred maximal function by
Theorem~\ref{thm:matrix} with $v=\infty$. Increasing $v$ from
$\max(p,u)$ to infinity gives equivalent norms by
Theorems~\ref{thm:large} and~\ref{thm:mass} and the single-cell
criterion at the start of this section. This proves \eqref{eq:swap}.

\smallskip
\noindent\emph{What can be tested at one width.}
Let $m\{I\}=|I|^{-1}$ and $Ac(s)=\sum_{I\ni s}c_I/|I|$.
For each finite array $c_I\ge0$ the parallelograms in the proof
of Lemma~\ref{lem:forestall} give
\[
                     \|Ac\|_{L^b(\mu)}
              \lesssim S_{b,u}\|c\|_{L^{p,u}(m)} .
\]
Indeed use one common $h$ with $h\le\min_{c_I>0}|I|$ and
$a_{h,I}=h^{-2/p}c_I$. When $u=p$, the full matrix with $v=p$
reduces to $A$ for the upper bound. By Minkowski in $\ell^p$,
\[
 \|\mathcal T a(s)\|_{\ell^p}
 \le A\left(\left(\sum_h h^2|a_{h,I}|^p\right)^{1/p}\right)(s).
\]
Thus $M_{b,p}\lesssim S_{b,p}$ for all $b$, also for centred tubes.
A single cell forces $m_I^{1/b}|I|^{-1/q}\lesssim S_{b,u}$,
where $m_I=\mu(I)$. This suffices for $b>p$ and $u\le b$
by Theorem~\ref{thm:large} and the start of this section.

For $b=p$ and $u<p$ test on a finite collection inside $J$.
With $W_j=\sum_{I:\ell_I=j}m_I^q/|I|$ in that collection, take
$c_I=\lambda_{\ell_I}m_I^{q-1}$ for $\lambda_j\ge0$. Since
$m_I$ is comparable within each group and $u/p\le1$, the
distribution formula gives
\[
 \|c\|_{L^{p,u}(m)}\lesssim
        \|(\lambda_j W_j^{1/p})_j\|_{\ell^u},\qquad
 \int_J Ac\,d\mu=\sum_j\lambda_j W_j.
\]
Use H\"older on $J$ and optimise in $\lambda$ to bound
$\|(W_j)_j\|_{\ell^{u'/q}}\lesssim m_J S_{p,u}^q$.
Now \eqref{eq:massbin} gives the result.

If $b>q$, summing $m_I\lesssim S_{b,u}^b|I|^{b/q}$ at a fixed
depth rules out finite $S_{b,u}$. If $b=q$, finiteness implies
a bounded density, since the cell bound extends to intervals. By dyadic differentiation there are $N$ disjoint
cells of distinct lengths with $m_I\gtrsim_\mu |I|$, for arbitrary
$N$. Indeed take distinct density points and then sufficiently
fine cells. On these cells $c_I=|I|^{1/p}$ has norm $O(N^{1/u})$
by geometric summation, whereas $\|Ac\|_{L^q(\mu)}\gtrsim_\mu N^{1/q}$.
This excludes $u>q$.

\smallskip
\noindent\emph{Separating the widths.}
If $\nu$ is $\beta$-Frostman with $\beta>p-1$, then uniformly in $h$,
\begin{equation}\label{eq:fixedinterp}
 h^{1/r}\|\K_h f\|_{L^{\beta q,u}(\nu)}\lesssim\|f\|_{p,u}.
\end{equation}
Indeed for $1<p_0<p<p_1<1+\beta$ use \eqref{eq:off} with
$b_i=\beta p_i'>p_i$, then interpolate as in
Theorem~\ref{thm:large}. The powers $1-2/p_i$ interpolate to
$-1/r$. One may first linearise over finitely many rational
translations, with bounds independent of the choice.

If $u>p$ and $b<\min(u,q)$ take a regular probability of dimension
$\max(b,p)/q<\beta<\min(u/q,1)$. Then \eqref{eq:fixedinterp} and
the finite-measure embedding give $S_{b,u}<\infty$, but
Corollary~\ref{cor:scalereg} gives $M_{b,u}=\infty$.

Finally suppose $u<p$ and $b<p$. Choose
$\max(0,1-b/u)<\alpha<1-b/p$ and normalise the decreasing density
\[
                s^{b/q-1}(1+\log(1/s))^{-\alpha},\qquad 0<s<1 .
\]
For $F=h^{1/r}\K_h f$, rearrangement against this density gives
\[
 \|F\|_{L^b(\mu)}^b\lesssim
 \sum_{j\ge0}(1+j)^{-\alpha}
          \big[4^{-j/q}F^*(4^{-j-1})\big]^b
 \lesssim \|F\|_{L^{q,u}(ds)}^b .
\]
The last step uses H\"older when $u>b$ and sequence inclusion
otherwise. Hence \eqref{eq:fixedinterp} with Lebesgue measure
gives $S_{b,u}<\infty$. In the matrix take just the entries $a_{h_j,I_j}=1$ for
$N\le j<2N$, $h_j=4^{-j}$ and $I_j=[4^{-2j},2\cdot4^{-2j})$.
Each input weight is one. On $I_j$ the output is at least
$|I_j|^{-1/q}$ and $m_{I_j}\asymp j^{-\alpha}|I_j|^{b/q}$.
Thus the ratio is $\gtrsim N^{(1-\alpha)/b-1/p}$, which tends
to infinity. The common rescaling in Theorem~\ref{thm:matrix}
makes $h_j/|I_j|\le1$ for all the rescaled widths.
\end{proof}

\section{One compact set at every scale}\label{sec:simultaneous}

For a nonempty compact set $E\subset[0,1]$ define
\[
 \TubeCap_\delta(E)=\sup_{\varnothing\ne F\subset E,\ F\ {\rm finite}}
         \TubeCap\big(\{(s,\delta)\mid s\in F\}\big).
\]
The kernel $1/\max(\delta,|s-t|)$ is continuous, so atomic approximation
allows all probabilities on $E$. Thus $\TubeCap_\delta(E)=\delta C_\delta^1(E)$
in \cite[(2.1)--(2.2)]{Fal}. Write $K(\delta)$ for the open Euclidean
$\delta$-neighbourhood of $K$ and $A_x=\{y\mid(x,y)\in A\}$.

\begin{thm}\label{thm:simultaneous}
For every such $E$ there is a compact set $K$ containing a segment
$\{(x,sx+b(s))\mid |x|\le1\}$ for each $s\in E$, with $|b(s)|\le16$,
such that
\begin{equation}\label{eq:simultaneous}
 \sup_{x\in\R}|K(\delta)_x|\lesssim\TubeCap_\delta(E)
 \qquad (0<\delta\le1).
\end{equation}
In particular $|K(\delta)|\asymp\TubeCap_\delta(E)$ at every scale.
The lower bound for area holds for any set containing a unit segment
of each slope in $E$, with arbitrary translations.
\end{thm}

For $E=[0,1]$ the order $1/L(\delta)$ and section estimates go back to
Keich \cite[Sections 2--3]{Keich}. See also \cite[Remark 4.4]{FdS}
and \cite{BP,Altaf}. Random trees occur in the Cantor-direction
constructions of Bateman and Katz \cite{BK} and Kroc and Pramanik
\cite{KP} for spatial maximal operators. For independent subtree bounds
on Favard length see Chang, Shmerkin and Suomala \cite[Lemma 3.5]{CSS}
and Chang, D\k{a}browski and Del Nin \cite[Sections 4--5]{CDN}.
Here we prescribe the slope projection and cut the tree according to
its capacity to control every section.

\begin{proof}
For the area lower bound apply the proof of \eqref{eq:union} to the
vertical $\delta/2$-thickenings of any finite list of unit segments.
Their horizontal projections have length at least $1/\sqrt2$, so the
areas are comparable to $\delta$ and the same intersection bound holds.

Let $\delta_n=4^{-n}$ and let $c_n$ be the tree capacity of the level-$n$
cells meeting $E$. By \eqref{eq:tree}, $c_n\asymp\TubeCap_{\delta_n}(E)$
using one slope per occupied cell. The ratio $H_n=c_n/\delta_n\ge1$
is nondecreasing, since on slope pairs the normalised kernel
$\delta_n/r(i,j)$ stays at one until separation and then decreases.

\smallskip
\noindent\textit{Choosing the cut.}
Fix $n$ and abbreviate $\delta=\delta_n$, $c=c_n$, $k=\sqrt{H_n}$.
Choose the level $m$ with
\[
 R=4^{-m}\le c/k=k\delta<4R,
 \qquad 0\le m\le n,\qquad d=n-m.
\]
For each occupied cell $J$ at level $m$, let $c_J$ denote the tree
capacity of its occupied level-$n$ descendants. We claim that
\begin{equation}\label{eq:cut-sum}
 S=\sum_J c_J\lesssim c.
\end{equation}
First $c_J\lesssim R/(d+1)$ by \eqref{eq:tree}. For any probability on
these descendants each of the $d+1$ levels contributes at least $1/R$
to the sum of $\lambda(I)^2/|I|$ by Cauchy--Schwarz.

Give each $J$ mass $c_J/S$ distributed according to its minimiser, and
denote the resulting probability by $\lambda$. Its within-cell energy is
$1/S$. For pairs in different cells, grouping by the common ancestor gives
\[
 \frac1c\le\frac1S+
     \sum_{|I|>R}\frac{\lambda(I)^2}{|I|}.
\]
The levels with $|I|\ge8c$ contribute at most $1/(6c)$ since the sum of
squared masses is at most one per level. For $R<|I|<8c$ we have
$\lambda(I)\lesssim |I|/((d+1)S)$ by the bound for $c_J$ and disjointness.
There are $O(1+\log k)=O(d+1)$ such levels, as $k/4<R/\delta=4^d$.
Their contribution is $O(1/S)$, proving \eqref{eq:cut-sum}.

\smallskip
\noindent\textit{Controlling every section at one scale.}
Use the infinite random paths of Lemma~\ref{lem:placement}. Choose a
countable $E_0\subset E$ by taking one slope in each occupied cell at
every level. For $a>0$ put
\[
 L_a(x)=\left|\bigcup_{s\in E_0}
        (sx+b(s)-a,sx+b(s)+a)\right|.
\]
At a fixed $|x|\le2$ let $Y_J(x)$ be the corresponding length for
$E_0\cap J$ with $a=3\delta$. These variables are independent, since
removing the translation common to $J$ leaves its length unchanged.
The tail of a path below $J$ has absolute value at most $16R$, so
\[
 0\le Y_J(x)\le40R,\qquad \E Y_J(x)\lesssim c_J.
\]
For the expectation, exhaust $E_0\cap J$ by finite lists in
Lemma~\ref{lem:placement}. Every such list has tree capacity at most
$c_J$ since repeated labels in a terminal cell can be merged.
In particular, \eqref{eq:cut-sum},
independence and $e^u\le1+(e-1)u$ on $[0,1]$ imply
\[
 \E\exp\left(\frac1{40R}\sum_J Y_J(x)\right)
       \le \exp(C c/R).
\]
Thus $\Pp(\sum_JY_J(x)>40(C+A)c)\le e^{-Ak}$ for $A\ge1$ since $c/R\ge k$.

Take a grid in $[-2,2]$ of mesh at most $\delta/R$ with $O(k)$ points.
For $|x-x'|\le\delta/R$ the length from $E_0\cap J$ at $x$ and radius
$2\delta$ is at most $Y_J(x')$. To see this, subtract the left endpoint
of $J$ times the horizontal coordinate from each centre. Each remaining
centre moves by at most $\delta$. Thus outside an event of probability
$O(k e^{-Ak})$ we have $L_{2\delta}(x)\le40(C+A)c$ for every $|x|\le2$.

\smallskip
\noindent\textit{Passing to all scales.}
For fixed $x$, $L_{2\delta}(x)/\delta$ increases as $\delta$ decreases.
For finitely many centres this follows by writing the quotient as $4$
plus the sum of $\min(4,g/\delta)$ over consecutive gaps $g$. Now take
the supremum over finite subfamilies.

For an arbitrary finite horizon $N$, group $0\le n\le N$ by
$4^j\le H_n<4^{j+1}$, $j\ge0$. Test only the last index of each nonempty
group. The probability of any failure is at most
$C'\sum_{j\ge0}2^{j+1}e^{-A2^j}<1/2$ for a fixed large $A$. On success,
monotonicity of the quotient gives
$L_{2\delta_n}(x)\le160(C+A)c_n$ throughout every group. The events
that the relaxed bound holds at every index up to $N$ are decreasing. They are measurable because $L_a(x)$ is the supremum
of continuous finite-family lengths and it
suffices to test rational $x$ in $[-2,2]$. Hence some realisation works
for every $n$.

Take $K$ to be the closure of the segments for $E_0$. It is compact and
contains the required segment for every $s\in E$, since slopes in the same
cell $I$ have intercepts differing by at most $32|I|$. For $|x|\le2$,
$|K(\delta_n)_x|\le L_{2\delta_n}(x)$ by the slope bound, and the other
sections are empty. Rounding $\delta$ upwards to a four-adic scale changes
the capacity by at most a factor of four by kernel comparison. This proves
\eqref{eq:simultaneous} and integration gives the area upper bound.
\end{proof}
\subsection{How much do the numbers of occupied cells determine?}

Let $N_k(E)$ count the level-$k$ cells meeting $E$. Fix counts
$N_0=1$, $N_k\le N_{k+1}\le4N_k$ up to depth $n$. For an occupied
tree $T$ with these counts put
\[
 \Lambda_q(T)=
 \left(\min_{\lambda}\sum_{I\in T}\frac{\lambda(I)^q}{|I|}\right)^{-1/(q-1)},
 \qquad Z_q=\left(\sum_{k=0}^n 4^k N_k^{1-q}\right)^{-1/(q-1)} ,
\]
where $\lambda$ is a probability on its terminal cells.
At width $h=4^{-n}$ with one direction in each of these cells,
$\kappa_a=h^{2-a}\Lambda_{a'}$. For $q=2$ summing the weights
of common ancestors gives $c_n=4\Lambda_2/(3+\Lambda_2)$.

\begin{prop}[Extremal trees for prescribed counts]\label{prop:profile}
For every $q>1$ the following rule minimises $\Lambda_q$ exactly.
Order each generation from left to right. Give each parent one child,
then assign the remaining children from the rightmost parent leftwards,
filling each parent to four before moving on. The same tree minimises
at every truncation. Moreover $Z_q/2\le\max_T\Lambda_q(T)\le Z_q$.
\end{prop}

\begin{proof}
We recall the capacity recursion \cite[Theorem~30 in the preprint]{ARSW}.
For the subtree at $I$ let $e_I$ be its minimum unit-mass energy times
$|I|$ and put $x_I=e_I^{-1/(q-1)}$. Leaves have value one.
Splitting unit mass over the children $J$ gives
\[
 e_I=1+4\min_{(t_J)}\sum_J e_Jt_J^q
     =1+4\Big(\sum_J x_J\Big)^{1-q},\qquad
 x_I=F\Big(\sum_J x_J\Big).
\]
Here the minimum is over probability vectors and is attained at
$t_J\propto x_J$. Put $F(t)=t/(4+t^{q-1})^{1/(q-1)}$.
Since $F'(t)=4(4+t^{q-1})^{-q/(q-1)}$, $F$ is increasing and concave.

At every level the proposed values are nondecreasing and their
first $j$ terms have sum at most that of the $j$ smallest values in
any competing tree. This holds at the leaves. Suppose there are
$M$ children of $N$ parents. Any $j$ parents together have at least
$K_j=\max(j,M-4(N-j))$ children. Our first $j$ parents have exactly
the first $K_j$ children, with group sizes nondecreasing. Thus the
claim holds for the sums before applying $F$. It survives application
of $F$ by concavity. Indeed for sorted vectors $u,w$ with these
partial sum inequalities,
\[
 \sum_{i\le j}(F(u_i)-F(w_i))
 \le\sum_{i\le j}F'(w_i)(u_i-w_i)\le0
\]
by summation by parts. At the root this proves minimality. The rule
uses only adjacent counts, so it also works for every shorter tree.
For a related majorisation argument for trees of height two see
\cite[Proposition~6]{PP}.

H\"older at each level gives $\Lambda_q\le Z_q$.
For the converse start with one leaf of mass one in a queue.
Repeatedly remove its first leaf and append two children of half
its mass, recording the leaves at sizes $N_k$. The masses differ
by at most a factor of two. From size $N$ to size $4N$ each
original leaf is replaced by four grandchildren. Thus between records
each leaf has at most four descendants, which can be assigned to
distinct four-adic children. The inherited masses are at most
$2/N_k$ at level $k$, giving $\Lambda_q\ge Z_q/2$.
\end{proof}

We next quantify the largest possible discrepancy when the counts
are allowed to vary but agree for the two sets.
\begin{prop}\label{prop:counts}
Let $\delta=4^{-n}$. Among pairs of nonempty compact subsets $E,F$ of
$[0,1]$ satisfying $N_k(E)=N_k(F)$ for $0\le k\le n$, one has
\[
 \sup_{E,F}\frac{\TubeCap_\delta(F)}{\TubeCap_\delta(E)}
       \asymp \frac{n+1}{\log(n+2)} .
\]
The lower bound is attained up to constants by finite sets with identical
counts even at all finer levels.
\end{prop}

\begin{proof}
Write $N_k$ for the common counts. By \eqref{eq:tree} and
Cauchy--Schwarz at each level, the tree capacity satisfies
$1/c_n(F)\gtrsim\sum_{k=0}^n4^k/N_k$. For $E$ choose one occupied
terminal descendant per occupied level-$k$ cell, each of mass $1/N_k$.
Number these choices from left to right. The smallest common ancestor
of choices $i<j$ contains at least $j-i+1$ level-$k$ cells. Including
the diagonal and summing a harmonic series gives
\[
 \frac{1}{c_n(E)}\lesssim
 \frac{4^n+4^k M}{N_k},
 \qquad M=1+\log_4 N_n\le n+1.
\]
It follows that
\[
 \frac{c_n(E)}{c_n(F)}
 \gtrsim\sum_{k=0}^n\frac1{4^{n-k}+M}
 \gtrsim\frac{1+\log M}{M}
 \gtrsim\frac{\log(n+2)}{n+1},
\]
retaining the terms with $4^{n-k}\le M$.

For the reverse bound suppose $n$ is large and put
$a=\lceil\log_4 n\rceil$, $r=4^{-a}$ and $m=n-2a$. Form $E$ by choosing
one point in each level-$n$ cell inside $[0,r)$ and one point in each
level-$m$ cell outside $[0,r)$. The resulting counts are
\[
 N_k=4^k\quad (k\le m),\qquad
 N_k=(1-r)4^m+4^{k-a}\quad (m<k\le n).
\]
The first part of $E$ has capacity $O(r/(n-a+1))$ by the subtree bound
in the proof of \eqref{eq:cut-sum}. The remaining points have total
capacity at most $4^m\delta$ by the diagonal. Capacities are subadditive
here, since for masses $t,1-t$ on two parts of capacities $u,v$ the
energy is at least $t^2/u+(1-t)^2/v\ge1/(u+v)$. Thus $c_n(E)\lesssim n^{-2}$.

For the same counts take $F$ given by the queue construction in
Proposition~\ref{prop:profile}, with one point per terminal cell.
Then
\[
 \frac1{c_n(F)}\lesssim\sum_{k=0}^n \frac{4^k}{N_k}
 \le m+1+(n-m)4^a\lesssim n\log n.
\]
The capacity comparison now gives the claimed ratio. Each set has just
one point per occupied terminal cell, so the counts agree for $k>n$ too.
\end{proof}
\appendix
\section{The cost of centring in Lorentz spaces}\label{sec:loss}

We determine how much it can cost in a Lorentz space to replace
all moving tests by centred ones. For $1<p<\infty$, $1\le u\le\infty$
let $C_{p,u}$ be the infimum of the constants $C$ such that given
$f\ge0$ in $L^{p,u}(\R^2)$ one can find $g\ge0$ with
\[
 \|g\|_{p,u}\le C\|f\|_{p,u},\qquad
 \A_h f(s)\le\K_h^0g(s)
             \quad(s\in[0,1],\ 0<h\le1).
\]
Here $\A$ is defined in Section~\ref{sec:model}. We allow $g$ to
depend on $p,u$. By \eqref{eq:centre} and \eqref{eq:lorcent},
$C_{p,u}$ is finite for $1<p<2$.

\begin{thm}\label{thm:centcost}
With absolute comparison constants,
\[
 C_{p,u}\asymp (2-p)^{-(1/u-1/2)_+}
             \qquad(1<p<2,\ 1\le u\le\infty).
\]
At $p=2$ it is bounded by an absolute constant for $u\ge2$ and
infinite for $u<2$. For $p>2$ it is always infinite. The same
conclusions hold with $\K$ in place of $\A$.
\end{thm}

For $u\ge p$ near $p=2$ we need a comparison at the level of the
dual sums. For $L^2$ itself it follows by counting pairs. For
$L^{2,1}$ the same total pair count could in principle be spread
over many more values of the multiplicity. We will control this
spreading by looking at successive bands in $x$ in the
centred configuration.

\begin{lem}\label{lem:lorentzbush}
For a finite list as in Lemma~\ref{lem:bush}, set
$F=\sum_i c_i\ind_{P_i}$ and $G=\sum_i c_i\ind_{T_i^0}$.
Then with an absolute constant
\begin{equation}\label{eq:lorentzbush}
 \|F\|_{q,w}\lesssim\|G\|_{q,w}
               \qquad(2\le q\le9/4,\ 1\le w\le q).
\end{equation}
\end{lem}

\begin{proof}
Discard zero coefficients and order the labels by nonincreasing
width. We may assume the list is nonempty. For $d\ge0$ an integer
put
\[
 M_i(d)=\sum_{\substack{k\le i\\|s_i-s_k|\le2^d h_k}}c_k,\qquad
 E_{n,d}=2^{n-d}\sum_{i:\,2^n\le M_i(d)<2^{n+1}} c_i h_i ,
 \qquad Z_{n,j}=\sum_{d\ge j}E_{n,d}.
\]
Here $n\in\mathbb Z$, $j\ge0$. Only finitely many $n$ occur and
the tails in $d$ converge. Define
\[
 B_l=2^{2l}|\{G\ge2^l\}|,\qquad
 D_l=\sum_{k\in\mathbb Z}2^{-|k-l|/2}B_k .
\]
The key estimate is
\begin{equation}\label{eq:centtail}
                           Z_{n,j}\lesssim D_{n-j}.
\end{equation}

\smallskip
\noindent\emph{Reading the same labels at a larger horizontal distance.}
On the whole slope axis put
$J_i(d)=[s_i-2^dh_i,s_i+2^dh_i]$ and
$H_d(z)=\sum_i c_i\ind_{J_i(d)}(z)$.
If $2^{-d-1}<x\le2^{-d}$ then $G(x,xz)\ge H_d(z)$. The change
of variables $y=xz$ contributes $\int_{2^{-d-1}}^{2^{-d}} x\,dx
=3\cdot2^{-2d}/8$. Hence
\begin{equation}\label{eq:centread}
 \sum_{d\ge0}2^{-2d}2^{2l}|\{H_d\ge2^l\}|\lesssim B_l .
\end{equation}
Write $\Omega_{n,d}=\{H_{d+1}\ge2^n\}$. If $M_i(d)\ge2^n$ then
$J_i(d)\subset\Omega_{n,d}$, because $h_i\le h_k$ for $k\le i$.
In particular $J_i(d-j)$ is contained there for $d\ge j$.
Integrating over these smaller intervals yields
\[
 Z_{n,j}\lesssim\sum_{d\ge j}2^{-2(d-j)}2^{n-j}
                          \int_{\Omega_{n,d}}H_{d-j}(z)\,dz .
\]
Where $H_{d-j}\ge 2^{-a}2^{n-j}$, for a fixed positive integer
$a$, group by dyadic values $2^l$ and apply \eqref{eq:centread}.
This part is at most
\[
 C\sum_{l\ge n-j-a}2^{n-j-l}B_l\lesssim_a D_{n-j}.
\]
The rest is at most $C2^{-a}\sum_{d\ge j}2^{2n-2d}|\Omega_{n,d}|$.

At a point of $\Omega_{n,d}$, at least $2^{n-1}$ of the sum
$H_{d+1}$ comes from labels $i$ at which the partial sum through
$i$ is already at least $2^{n-1}$. For each such contributing
label $M_i(d+2)\ge2^{n-1}$, by the triangle inequality for the
slopes. Integrating gives
\[
 2^{n-1}|\Omega_{n,d}|
 \le\sum_{i:\,M_i(d+2)\ge2^{n-1}} c_i |J_i(d+1)|.
\]
Use $|J_i(d+1)|=2^{d+2}h_i$ and group by the dyadic values
of $M_i(d+2)$. This gives, first for each $d$ and then in the sum,
\begin{align*}
 2^{2n-2d}|\Omega_{n,d}|&\le32\sum_{k\ge n-1}2^{n-k}E_{k,d+2},\\
 Z_{n,j}&\le C_a D_{n-j}+ C2^{-a}\sum_{k\ge n-1}2^{n-k} Z_{k,j}.
\end{align*}
For fixed $j$ divide by $D_{n-j}$ and take the supremum over $n$.
It is finite before absorption since the list is finite.
As $D_{k-j}/D_{n-j}\le2^{|k-n|/2}$, a fixed large $a$ proves
\eqref{eq:centtail}.

\smallskip
\noindent\emph{Distributing the pair counts.}
Write $F_i=\sum_{k\le i} c_k\ind_{P_k}$ and put
\[
 P_{i,t}=P_i\cap\{2^t\le F_i<2^{t+1}\},\qquad
 Y_t=2^t\sum_i c_i|P_{i,t}|.
\]
On $\{2^t\le F<2^{t+1}\}$ the contributing labels with
$F_i\ge2^{t-1}$ carry at least $2^{t-1}$ in total. Hence
\[
 2^{2t}|\{2^t\le F<2^{t+1}\}|\lesssim Y_t+Y_{t-1}.
\]
For $k\le i$ let $e_{ik}$ be the least integer $d\ge0$ with
$|s_i-s_k|\le2^dh_k$. In the sum for $F_i$ on $P_{i,t}$ we may
discard $k$ with $M_i(e_{ik})<2^{t-1}$ and still retain at least
$2^{t-1}$, since $M_i(d)$ is cumulative. Thus
\[
  Y_t\le2\sum_{d\ge0,\,n\ge t-1}X_{n,d,t},\qquad
  X_{n,d,t}=\sum_{i:\,2^n\le M_i(d)<2^{n+1}}
       c_i\sum_{\substack{k\le i\\e_{ik}=d}}c_k|P_{i,t}\cap P_k|.
\]
We have
\begin{equation}\label{eq:centpairs}
 \sum_t X_{n,d,t}\lesssim E_{n,d},\qquad
 X_{n,d,t}\lesssim 2^{t-n+d} E_{n,d}.
\end{equation}
For the first, the $P_{i,t}$ are disjoint in $t$ and
$|P_i\cap P_k|\lesssim h_i 2^{-d}$ by \eqref{eq:pair}.
For the second, $F_i<2^{t+1}$ on $P_{i,t}$ and $|P_i|=4h_i$.

\smallskip
\noindent\emph{Summation.}
Put $\alpha=w/q$ and $\eta=(q-2)\alpha$, so $4/9\le\alpha\le1$
and $0\le\eta\le\alpha/4$. Whenever $n-d\le t\le n+1$,
\eqref{eq:centtail} gives $D_t\gtrsim Z_{n,d}$ by monotonicity
of the tail in its second index, using $D_{n+1}\ge D_n/\sqrt2$.
For $t<n-d$ we still have $D_t\gtrsim2^{-(n-d-t)/2}Z_{n,d}$.
The two estimates in \eqref{eq:centpairs}, used on these
respective ranges, give
\[
 \sum_{t\le n+1} X_{n,d,t}D_t^{\alpha-1}
                \lesssim E_{n,d}Z_{n,d}^{\alpha-1},
\]
omitting zero terms. Since $E_{n,d}=Z_{n,d}-Z_{n,d+1}$, the sum
on the right over $d$ is at most $Z_{n,0}^\alpha/\alpha$.
To pass from the layers of $F$ to the Lorentz norm, write
$|\{F\ge2^t\}|$ as the sum of their measures over levels $l\ge t$.
Raise to $\alpha\le1$ and sum the geometric weights $2^{wt}$
first in $t\le l$. In the term linear in $Y_t$ below, use
$2^{\eta t}\le 2^{\eta(n+1)}$ for the retained pairs. This gives
\begin{align*}
 \|F\|_{q,w}^w
 &\lesssim\sum_t 2^{\eta t}Y_t^\alpha
 \le\sum_t 2^{\eta t}(D_t^\alpha+Y_t D_t^{\alpha-1})\\
 &\lesssim\sum_n 2^{\eta n}(D_n^\alpha+Z_{n,0}^\alpha)
 \lesssim\sum_n 2^{\eta n}B_n^\alpha
 \lesssim\|G\|_{q,w}^w .
\end{align*}
For the penultimate estimate use \eqref{eq:centtail} and
$\eta\le\alpha/4$ to sum the geometric kernel defining $D_n$.
\end{proof}

\begin{proof}[Proof of Theorem~\ref{thm:centcost}]
\emph{Uniform estimates away from two.}
For $1<p\le9/5$ we remove the loss in \eqref{eq:lorcent}
as $p$ tends to one. Split $f$ into rank blocks
$2^j\le t<2^{j+1}$ with supports $E_j$ of area at most $2^j$.
Use the contraction $S$ chosen for the entire $f$ and put
$v_j=S\ind_{E_j}$. We can replace $v_j$ by $w_j\ge0$ satisfying
\[
  |\{w_j>0\}|\le 2^{j+1},\qquad \|w_j\|_2\le 2\cdot 2^{j/2},
  \qquad \int_T w_j\ge\int_T v_j
\]
for every centred tube $T$. Keep $v_j\ind_{\{v_j>1\}}$.
On each ray replace the part $v_j\ind_{\{v_j\le1\}}$ by an
indicator of the initial interval of equal integral for $r\,dr$,
and add it to the part kept. This is measurable by polar integration.
Every $T$ cuts out an initial interval on the ray, so the integral
can only increase. Both norm estimates follow from the contractions.

Set $g=\sqrt3\sum_j f^*(2^j)w_j$. It gives the desired
domination by positivity, \eqref{eq:centre} and approximation
by finite blocks in $L^1+L^2$. At rank $2^k$ the blocks $j<k-2$
have combined support of area at most $2^{k-1}$. By the $L^2$
bound on the rest,
\[
 2^{k/p}g^*(2^k)\lesssim\sum_{j\ge k-2}
        2^{-(j-k)(1/p-1/2)}\,2^{j/p}f^*(2^j).
\]
The kernel has bounded sum in this range. Taking $\ell^u$ proves
the uniform bound, since the discrete and continuous Lorentz
expressions are uniformly comparable by monotonicity.

\smallskip
\noindent\emph{Uniform bound for $u\ge p$ near two.}
Let $9/5\le p\le2$, $q=p'$, $w=u'$, so $2\le q\le9/4$ and $1\le w\le q$.
Normalise $\|f\|_{p,u}=1$. With $Q=[-1,1]\times[-2,2]$ consider
the convex set of functions
\[
 \mathcal B=\{g\ge0:\supp g\subset Q,\quad
       \|t^{1/p}g^{**}(t)\|_{L^u(dt/t)}\le q\},\qquad
 g^{**}(t)=t^{-1}\int_0^t g^*(v)\,dv .
\]
It is weakly compact in $L^{3/2}(Q)$. Indeed the indicated bound
gives a uniform weak $L^p$ bound by integration on $[t/2,t]$,
and hence boundedness in $L^{3/2}(Q)$. The set is norm closed
by Fatou's lemma, since $t g^{**}(t)$ is the supremum of integrals
over sets of measure at most $t$.

For a nonzero sum $G$ as in Lemma~\ref{lem:lorentzbush}, assign
values to $g$ in the same decreasing order as $G$, splitting
ties by nonatomicity. On the positive ranks of $G$ use
\[
        g^*(t)=\|G\|_{q,w}^{1-w}
           t^{-1/p}\big(t^{1/q}G^*(t)\big)^{w-1},
\]
and use zero elsewhere. This is nonincreasing since $w/q-1\le0$.
Direct integration gives $\|g\|_{p,u}=1$ and
$\int Gg=\|G\|_{q,w}$, also when $w=1$ and $u=\infty$.
Hardy's inequality gives $g\in\mathcal B$. Thus
\[
 \int F f\le\|F\|_{q,w}\lesssim\|G\|_{q,w}
                    \le\sup_{g\in\mathcal B}\int Gg.
\]
Apply the same separation and compactness argument as for
\eqref{eq:centre}, using the weakly continuous integrals over
the centred tubes. An absolute multiple of one member of
$\mathcal B$ suffices for all tests.

\smallskip
\noindent\emph{Upper bound for $1\le u\le p<2$, $p\ge9/5$.}
Use the operator $S$ from \eqref{eq:centre}. It is contractive
on $L^p$ by interpolation. For $0<|E|<\infty$, estimate
$\|S\ind_E\|_{p,1}$ by Cauchy--Schwarz up to rank $|E|$ and
the $L^1$ bound afterwards. This gives
\[
 \|S\ind_E\|_{p,1}
 \le |E|^{1/2}\left(\int_0^{|E|} t^{2/p-2}\,dt\right)^{1/2}
                   +|E|^{1/p}
 \lesssim (2-p)^{-1/2}|E|^{1/p}.
\]
By layer cake this bounds the $L^{p,1}$ norm of $S$ by
$O((2-p)^{-1/2})$. One may first take simple inputs, then use
monotone approximation and the continuity of $S$ on $L^p$.
For $1/u=1-\theta+\theta/p$ factor a unit input as in
Corollary~\ref{cor:match}, so
$f\le f_1^{1-\theta}f_p^\theta$ with both endpoint norms bounded
absolutely. Positivity gives
$Sf\le(Sf_1)^{1-\theta}(Sf_p)^\theta$ by the weighted arithmetic
and geometric mean inequality with arbitrary positive rational
rescalings. Take rearrangements at $2t$ and apply H\"older to get
\[
 \|Sf\|_{p,u}\lesssim (2-p)^{-(1-\theta)/2}
                      \le (2-p)^{-(1/u-1/2)} .
\]
Indeed $1/u-1/2=(1-\theta)/2+\theta(1/p-1/2)$.

\smallskip
\noindent\emph{Lower bounds even for moving tubes.}
The cost is at least one throughout, since at a single slope
and width the moving and centred averages have the same finite
positive operator norm by translation invariance.
Let $h=4^{-n}$, $n\ge1$. As in the proof of \eqref{eq:uniformR},
take the midpoints of all $4^n$ cells. By \eqref{eq:tree} and
Lemma~\ref{lem:placement} there is a union $E$ of tubes with
\[
 |E|\lesssim(n+1)^{-1},\qquad
              \K_h\ind_E(s)\gtrsim1\quad(0\le s\le1).
\]
Indeed each level costs at least one in the energy, and moving
a slope by at most $h/2$ preserves at least half the area of
the corresponding tube. If $g$ dominates these averages by
centred tests, then integration in the slope gives
\[
 1\lesssim\int g H_h\le\|g\|_{p,u}\|H_h\|_{q,u'},\qquad
 H_h=\frac1{4h}\int_0^1\ind_{T_h(s;0,0)}\,ds,\qquad q=p'.
\]
The slope interval at $x\ne0$ has length at most $2h/|x|$,
and $|y|\le|x|+h$ on the support. Consequently
\[
 H_h^*(t)\lesssim\min(h^{-1},t^{-1/2})\ind_{\{t\le8\}} .
\]
For $9/5\le p<2$ take $n=\lceil(2-p)^{-1}\rceil$, and at $p=2$
take arbitrary $n$. In both cases $h^{2/q-1}\lesssim1$. Splitting
at $h^2$ gives $\|H_h\|_{q,u'}\lesssim(n+1)^{1/u'}$, uniformly
including $u'=\infty$. Dividing by
$\|\ind_E\|_{p,u}\lesssim(n+1)^{-1/p}$ gives a lower bound
$\gtrsim(n+1)^{1/p-1/u'}$, which suffices for $u\le2$.
For fixed $p>2$ one has $q<2$, so $\|H_h\|_{q,u'}$
stays bounded as $n\to\infty$, while the input norm tends to zero.
\end{proof}

\par\bigskip
\begingroup
\small\raggedright
\setlength{\parindent}{0pt}
\begin{minipage}{\linewidth}
\textit{Hanlin Liu}, Southern University of Science and Technology\par
\textit{Email address}\enspace \href{mailto:liuhl@sustech.edu.cn}{\textsf{liuhl@sustech.edu.cn}}\par
\medskip
\textit{Yilun Chen}, Sun Yat-sen University\par
\textit{Email address}\enspace \href{mailto:chenylun3@mail.sysu.edu.cn}{\textsf{chenylun3@mail.sysu.edu.cn}}\par
\medskip
\textit{Aoqi Zhang}, Sun Yat-sen University\par
\textit{Email address}\enspace \href{mailto:zhangaoq3@mail.sysu.edu.cn}{\textsf{zhangaoq3@mail.sysu.edu.cn}}
\end{minipage}
\par
\endgroup
\end{document}